\documentclass{amsart}
\usepackage[a4paper, margin=1in]{geometry}
\usepackage{amssymb,mathtools}
\usepackage{tikz} 
\usepackage{subcaption}
\usepackage{hyperref}

\numberwithin{equation}{section}
\newtheorem{theorem}{Theorem}[section]
\newtheorem{definition}[theorem]{Definition}
\newtheorem{lemma}[theorem]{Lemma}
\newtheorem{prop}[theorem]{Proposition}
\theoremstyle{remark}
\newtheorem{remark}[theorem]{Remark}

\expandafter\providecommand\csname subjclassname@2020\endcsname{%
  \textup{2020} Mathematics Subject Classification}

\begin{document}

\author[Y. Kwon]{Yehyun Kwon}



\address{Department of Mathematics Education, Korea National University of Education, Cheongju 28173, Republic of Korea}
\email{yehyun.kwon@knue.ac.kr}

\title[Differences of spherical harmonic projections]{Estimates for Differences of Spherical Harmonic Projections}

\begin{abstract}
We study sharp estimates in Lebesgue spaces for differences of spherical harmonic projections on the unit sphere when the two degrees differ by a fixed positive even integer. We show that, for a range of exponent pairs, cancellation between the two projection kernels yields sharper bounds for their difference than for either projection alone. We determine the optimal growth rates of the operator norms as the degree tends to infinity. In dimensions four and higher, we also establish restricted weak-type and weak-type bounds at certain endpoints. A rescaling argument relating the projection difference to the Bochner--Riesz operator of order $-2$ on Euclidean space shows that the corresponding strong-type estimates fail at the same growth rates. Our proof of the upper bounds relies on estimates for Carleson--Sj\"olin type oscillatory integral operators that are uniform under dyadic rescaling.
\end{abstract}

\maketitle

\section{Introduction} 
\subsection{Spherical harmonic projections}
Let $\mathbb{S}^d$ denote the $d$-dimensional unit sphere centered at the origin in $\mathbb{R}^{d+1}$, and let $\mathcal{H}_n^d$ be the space of spherical harmonics of degree $n$ on $\mathbb{S}^d$. It is well known that $\mathcal{H}_n^d$ is the eigenspace of the Laplace--Beltrami operator $\Delta_{\mathbb{S}^d}$ corresponding to the eigenvalue $-n(n+d-1)$. For $n\ge 1$, the dimension of this space is given by
\[	\dim \mathcal{H}_n^d = \frac{(2n+d-1)(n+d-2)!}{n!(d-1)!}\simeq n^{d-1},	\]
whereas $\dim \mathcal{H}_0^d=1$ since $\mathcal{H}_0^d$ consists of constant functions. 

The spaces $\mathcal{H}_n^d$ ($n=0, 1, 2, \dots$) are mutually orthogonal with respect to the standard inner product $\langle f,g \rangle = \int_{\mathbb{S}^d} f \overline{g} \, d\sigma$, where $d\sigma$ is the surface measure on $\mathbb{S}^d$. Let $\Pi_n^d$ be the orthogonal projection onto $\mathcal{H}_n^d$ in $L^2(\mathbb{S}^d)$. Then every $f\in L^2(\mathbb{S}^d)$ admits the orthogonal expansion 
\[	f=\sum_{n=0}^\infty \Pi_n^d f,	\] 
which converges in the $L^2$-norm.

The main purpose of this paper is to obtain sharp estimates for the operator norms
\[	\|\Pi_{n+\lambda}^d-\Pi_n^d\|_{p\to q} = \sup \bigl\{ \|(\Pi_{n+\lambda}^d-\Pi_n^d)f\|_{L^q(\mathbb{S}^d)} \colon \|f\|_{L^p(\mathbb{S}^d)}=1 \bigr\},	\]
where $\lambda$ is a fixed positive even integer. Our goal is to determine the optimal growth rates of these norms as $n\to\infty$. Consequently, all implicit constants throughout this paper may depend on $d$, $p$, $q$, and $\lambda$, but remain independent of $n$. A detailed motivation for considering this difference of projections is deferred to the end of this section. 

For the single projection $\Pi_n^d$, several sharp estimates follow directly from classical results in spherical harmonics (see, e.g., \cite{Stein1971}). It is immediate that $\|\Pi_n^d\|_{2\to 2}=1$. Moreover, if $\{Y_j^{(n)}\}$ is an orthonormal basis of $\mathcal{H}_n^d$, the formula $\sum_j|Y_j^{(n)}(\zeta)|^2=\dim\mathcal H_n^d/\sigma(\mathbb S^d)$ yields $\|\Pi_n^{d}\|_{2\to \infty} \lesssim n^{\frac {d-1}2}$. By duality, it follows that $\|\Pi_n^d\|_{1\to 2} \lesssim n^{\frac {d-1}2}$. Since $\Pi_n^d$ is a projection, composing these estimates yields $\|\Pi_n^d\|_{1\to \infty} \lesssim  n^{d-1}$. All these estimates are sharp.

In contrast, cancellation between the kernels of $\Pi_{n+\lambda}^d$ and $\Pi_n^d$ leads to an improvement in the $L^1\to L^\infty$ bound. More precisely, for each fixed positive even integer $\lambda$,
\begin{equation}\label{e:1infty}
	\|\Pi_{n+\lambda}^d-\Pi_n^d\|_{1\to\infty} \simeq
	\begin{cases}
	n^{d-2} & \text{if } d\ge3,\\
	n^{1/2} & \text{if } d=2.
	\end{cases}
\end{equation}
The upper bounds in \eqref{e:1infty} also follow from the step-two difference estimates for normalized Gegenbauer polynomials proved by Dai, Feng, and Tikhonov \cite[(2.2)]{Dai2016}. Dai, Gorbachev, and Tikhonov \cite{Dai2020} used such differences in their study of lacunary spherical polynomials. Our main result describes how the gain from cancellation depends on the exponents $(p,q)$.

Even for a single projection, obtaining sharp $L^p\to L^q$ estimates for general $(p,q)$ is considerably more delicate. Sogge \cite{MR835795} established the sharp estimate 
\[	\|\Pi_n^d\|_{p\to2} \simeq  n^{\max \{ \frac dp-\frac{d+1}2, \frac{d-1}2(\frac1p-\frac12) \}}	\]
for $d\ge 2$ and $1\le p \le 2$. In dimension two, Sogge also obtained sharp $L^p\to L^q$ estimates for a wider range of exponents \cite[Theorem 4.4]{MR835795}. His proof relied on optimal decay estimates for Carleson--Sj\"olin-type oscillatory integral operators (see Section~\ref{sec_prelim}). 

Building on Sogge's work, Kwon and Lee \cite{MR3888581} clarified the role of $L^p\to L^q$ estimates for oscillatory integral operators in governing the mapping properties of $\Pi_n^d$. Their estimates, together with the extension to $p>q$ explained below, give
\[	\|\Pi_n^d\|_{p\to q}\simeq n^{\max \{\frac{d-1}2 (\frac1p-\frac1q), \, \frac{d-1}2-\frac dq, \, \frac dp-\frac{d+1}2, \, d (\frac1p-\frac1q)-1 \}}	\]
for the range of exponents specified in Theorem~\ref{t:bessatsu} below. The triangle inequality gives corresponding upper bounds for the difference of the two projections. In dimensions two and three, these bounds, together with the $L^1\to L^\infty$ upper bound in \eqref{e:1infty}, yield by interpolation all the strong-type upper bounds in Theorem~\ref{t:diff}.

\begin{figure}[htbp]
\centering
\captionsetup{font=footnotesize} 
\begin{subfigure}[b]{0.48\textwidth}
        \centering
        \begin{tikzpicture} [scale=0.55] \scriptsize 
            \draw [<->] (0,10.7)node[above]{$1/q$}--(0,0) node[below left]{$O$}--(10.7,0) node[right]{$1/p$};
            \draw (0,10)node[left]{$F$}--(10,10)--(10,0) node[below]{$E$};
            \draw [dash pattern={on 2pt off 1pt}] (0,50/12)--(50/12,50/12)--(10-50/12,10-50/12)--(10-50/12,10);
            \draw (50/12,50/12)--(70/12, 250/84);
            \draw (10-50/12,10-50/12)--(10-250/84,10-70/12);
            \draw [dash pattern={on 2pt off 1pt}] (70/12,0)--(70/12, 250/84); 
            \draw [dash pattern={on 2pt off 1pt}] (10- 250/84, 10-70/12)--(10, 10-70/12);
            \draw (70/12, 250/84)--(10- 250/84, 10-70/12);
            \filldraw[black] (5,5) circle (2pt) node[above left]{$H$};
            \draw[fill=white, draw=black] (70/12,0) circle (2pt) node[below]{$A_1^d$};
            \draw[fill=white, draw=black] (70/12, 250/84) circle (2pt) node[right]{$B_1^d$};
            \draw[fill=white, draw=black] (50/12,50/12) circle (2pt) node[above]{$C^d$};
            \draw[fill=white, draw=black] (0, 50/12) circle (2pt)node[left]{$D^d$};
            \draw[fill=white, draw=black] (10-50/12,10) circle (2pt) node[above]{$D^{d\prime}$};
            \draw[fill=white, draw=black] (10-50/12,10-50/12) circle (2pt) node[right]{$C^{d\prime}$};
            \draw[fill=white, draw=black] (10-250/84,10-70/12) circle (2pt) node[above right]{$B_1^{d\prime}$};
            \draw[fill=white, draw=black] (10,10-70/12) circle (2pt) node[right]{$A_1^{d\prime}$};
            \draw (5.7, 4.3) node{$\mathcal{Q}_1^d$};
            \draw (3, 2) node{$\mathcal{R}_1^d$};
            \draw (8, 7) node{$\mathcal{R}_1^{d\prime}$};
            \draw (8, 2) node{$\mathcal{P}_1^d$};
        \end{tikzpicture}
        \caption{Conjectured range of sharp bounds}
        \label{fig1-1}
    \end{subfigure}
    \hfill 
    \begin{subfigure}[b]{0.48\textwidth}
        \centering
\begin{tikzpicture} [scale=0.55]\scriptsize
	\path [fill=lightgray] (0,0)--(0,60/16)--(38/8, 60/16)--(5,5)--(10-60/16,10-38/8)--(10-60/16,10)--(10,10)--(10,0)--(0,0);
	\draw [<->] (0,10.7)node[above]{$1/q$}--(0,0) node[below left]{$O$}--(10.7,0) node[right]{$1/p$};
	\draw (0,10)node[left]{$F$}--(10,10)--(10,0) node[below]{$E$};
	\draw [dash pattern={on 2pt off 1pt}] (0,60/16)--(38/8, 60/16)--(5,5)--(10-60/16,10-38/8)--(10-60/16,10);
	\draw (0,10)--(10,10)--(10,0);
	\draw [dash pattern={on 2pt off 1pt}] (0,50/12)--(50/12,50/12)--(10-50/12,10-50/12)--(10-50/12,10);
	\draw (38/8, 60/16)--(70/12, 250/84);
	\draw (10-60/16, 10-38/8)--(10-250/84,10-70/12);
	\draw [dash pattern={on 2pt off 1pt}] (70/12,0)--(70/12, 250/84);
	\draw (70/12, 250/84)--(10- 250/84, 10-70/12);
	\draw [dash pattern={on 2pt off 1pt}] (10, 10-70/12)--(10- 250/84, 10-70/12);
	\draw [dash pattern={on 2pt off 1pt}] (38/8, 60/16)--(50/12,50/12);
	\draw [dash pattern={on 2pt off 1pt}] (10-60/16, 10-38/8)--(10-50/12,10-50/12);
	\filldraw[black] (5,5) circle (2pt) node[above left]{$H$};
	\draw[fill=white, draw=black] (70/12,0) circle (2pt) node[below]{$A_1^d$};
	\draw[fill=white, draw=black] (70/12, 250/84) circle (2pt) node[right]{$B_1^d$};
	\draw[fill=white, draw=black] (50/12,50/12) circle (2pt);
	\draw[fill=white, draw=black] (38/8, 60/16) circle (2pt) node[below]{$\tilde{C}^d$};
	\draw[fill=white, draw=black] (0, 50/12) circle (2pt);
	\draw[fill=white, draw=black] (0, 60/16) circle (2pt)node[left]{$\tilde{D}^d$};
	\draw[fill=white, draw=black] (10-50/12,10) circle (2pt);
	\draw[fill=white, draw=black] (10-60/16, 10) circle (2pt) node[above right]{$\tilde{D}^{d\prime}$};
	\draw[fill=white, draw=black] (10-50/12,10-50/12) circle (2pt);
	\draw[fill=white, draw=black] (10-60/16, 10-38/8) circle (2pt) node[right]{$\tilde{C}^{d\prime}$};
	\draw[fill=white, draw=black] (10-250/84,10-70/12) circle (2pt) node[above right]{$B_1^{d\prime}$};
	\draw[fill=white, draw=black] (10,10-70/12) circle (2pt) node[right]{$A_1^{d\prime}$};
	\draw (5.7, 4.3) node{$\tilde{\mathcal{Q}}_1^d$};
	\draw (3, 2) node{$\tilde{\mathcal{R}}_1^d$};
	\draw (8, 7) node{$\tilde{\mathcal{R}}_1^{d\prime}$};
	\draw (8, 2) node{$\mathcal{P}_1^d$};
\end{tikzpicture}
	\caption{Region established in Theorem \ref{t:bessatsu} (shaded)}
	\label{fig1-2} 
    \end{subfigure}
    \caption{Riesz diagrams illustrating the
$(1/p,1/q)$-regions of sharp
$L^p\to L^q$ bounds for $\Pi_n^d$,
drawn for $d=6$.} 
    \label{fig1}
\end{figure}
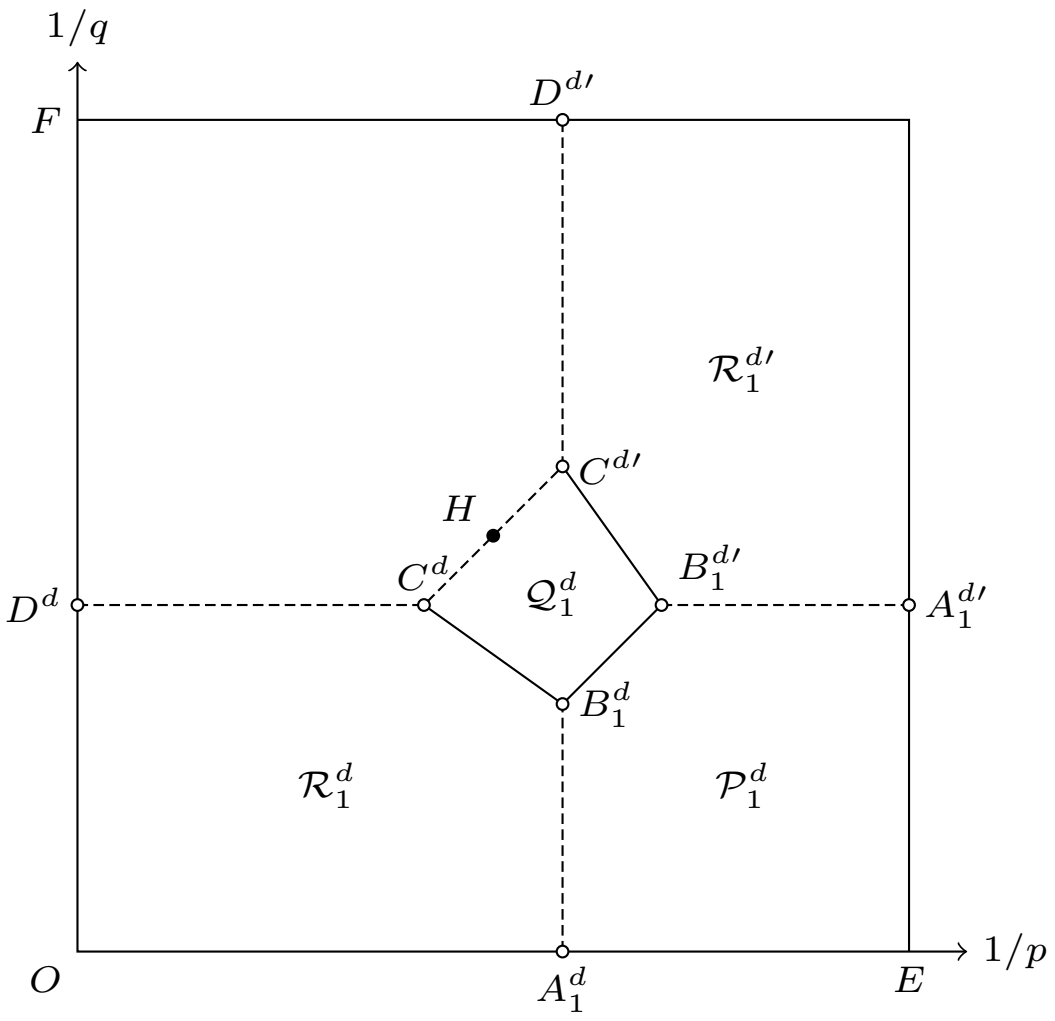
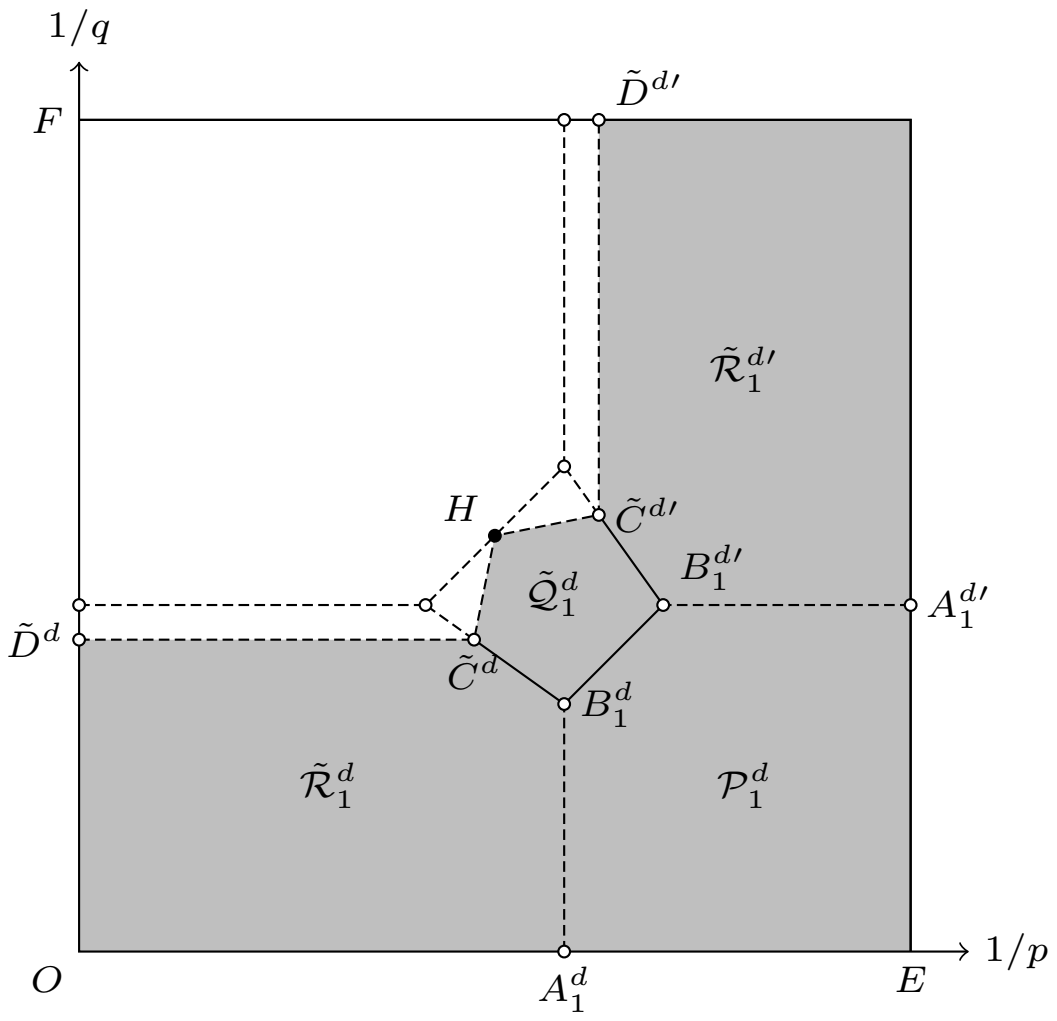

To state our main results and place them in the context of known sharp estimates for $\|\Pi_n^d\|_{p\to q}$, we introduce several points and regions in the Riesz diagram
\[	\mathfrak{R}\coloneqq \{(x,y)\in\mathbb R^2:0\le x,y\le1\}.	\]
These regions are illustrated in Figures \ref{fig1}--\ref{fig3}.

Let us define the points 
\[	O=(0,0), \ \  E=(1,0), \ \ F=(0,1), \ \  H=(1/2, 1/2)	\]
and, for each dimension $d\ge 2$, set
\begin{gather*}
A_1^d = \left(\frac{d+1}{2d}, 0 \right), \quad B_1^d = \left(\frac{d+1}{2d}, \frac{(d-1)^2}{2d(d+1)} \right), \quad C^d = \left(\frac{d-1}{2d}, \frac{d-1}{2d} \right),\\ 
D^d = \left(0, \frac{d-1}{2d} \right), \quad \tilde{C}^d = \left( \frac{d^2+d-4}{2(d-1)(d+2)}, \frac{d}{2(d+2)} \right), \quad  \tilde{D}^d = \left( 0, \frac{d}{2(d+2)} \right).
\end{gather*}
The points $B_1^d$, $C^d$, $\tilde{C}^d$, and $E$ are collinear, lying on the line $y=\frac{d-1}{d+1}(1-x)$. Furthermore, the points $\tilde{C}^d$ and $\tilde{D}^d$ correspond to the bilinear estimates for Carleson--Sj\"olin type oscillatory integral operators \cite{MR2264247}. We also adopt the following notation.

\begin{definition} \label{defn}
For each point $P=(x, y)\in \mathfrak{R}$, we define its dual point as $P'=(1-y, 1-x)$. Similarly, for any subset $\mathcal S\subset \mathfrak{R}$, we set $\mathcal S'=\{P'\in \mathfrak{R} \colon P\in \mathcal S\}$. For points $P_1, \dots, P_n\in \mathfrak{R}$, we denote by $[P_1, \dots, P_n]$ their convex hull. When $n=2$, we also use $(P_1,P_2)$ and $[P_1,P_2)$ to denote the open line segment $[P_1,P_2]\setminus\{P_1,P_2\}$ and the half-open line segment $[P_1,P_2]\setminus\{P_2\}$, respectively. 
\end{definition}

By Definition \ref{defn}, we have 
\begin{gather*}
A_1^{d \prime} =\left(1, \frac{d-1}{2d} \right),\quad B_1^{d \prime} = \left(\frac{d^2+4d-1}{2d(d+1)}, \frac{d-1}{2d} \right),\quad C^{d\prime} = \left(\frac{d+1}{2d}, \frac{d+1}{2d} \right), \\
D^{d\prime} =\left(\frac{d+1}{2d},1 \right), \quad\tilde{C}^{d\prime} = \left(\frac{d+4}{2(d+2)}, \frac{d(d+1)}{2(d-1)(d+2)} \right),\quad \tilde{D}^{d \prime} =\left(\frac{d+4}{2(d+2)}, 1\right).
\end{gather*}
We observe that the line segment $[B_1^d, B_1^{d\,\prime}]$ is contained in the line $x-y=\frac2{d+1}$. Now we define the regions $\mathcal{P}_1^d$, $\mathcal{Q}_1^d$, $\tilde{\mathcal{Q}}_1^d$, $\mathcal{R}_1^d$, and $\tilde{\mathcal{R}}_1^d$ in $\mathfrak{R}$ by 
\begin{align*}
\mathcal{P}_1^d  
	&= \left\{(x,y)\in \mathfrak{R} \colon x-y\ge \frac{2}{d+1}, \  x>\frac{d+1}{2d}, \ y < \frac{d-1}{2d} \right\}, \\
\mathcal{Q}_1^d  
	&= \{H\} \cup \left\{(x,y)\in \mathfrak{R} \colon \frac{d-1}{d+1}(1-x)\le y\le \frac{d+1}{d-1}(1-x), \ 0< x-y<\frac{2}{d+1} \right\}, \\
\tilde{\mathcal{Q}}_1^d  
	&= \{H\} \cup \left\{(x,y)\in \mathfrak{R} \colon \frac{d-1}{d+1}(1-x)\le y\le \frac{d+1}{d-1}(1-x), \  x-y< \frac{2}{d+1}, \right. \\
	&\qquad \qquad \qquad \qquad \qquad \left. y-\frac12 <\min \Bigl\{ (d-1) (x-\frac12),\, \frac{1}{d-1} (x-\frac12) \Bigr\} \right\}, \\
\mathcal{R}_1^d  
	&= \left\{(x,y)\in \mathfrak{R} \colon y\le \frac{d-1}{d+1}(1-x), \ x< \frac{d+1}{2d}, \  y<\frac{d-1}{2d} \right\}, \\
\tilde{\mathcal{R}}_1^d 
	&= \left\{(x,y)\in \mathfrak{R} \colon y\le \frac{d-1}{d+1}(1-x), \ x< \frac{d+1}{2d}, \  y<\frac{d}{2(d+2)} \right\}.
\end{align*}
Using the notation introduced in Definition \ref{defn}, we can express these regions as
\begin{align*}
\mathcal{P}_1^d 
	&= \big[A_1^d, B_1^d, B_1^{d\prime}, A_1^{d\prime},E \big] \setminus \big( \big[A_1^d, B_1^d\big] \cup \big[A_1^{d\prime}, B_1^{d\prime} \big] \big), \\
\mathcal{Q}_1^d 
	&= \big[B_1^d, C^d, C^{d\prime},  B_1^{d\prime} \big] \setminus \big(\big[C^d, H\big) \cup \big[C^{d\prime}, H\big) \cup \big[B_1^d, B_1^{d\prime}\big] \big), \\ 
\tilde{\mathcal{Q}}_1^d 
	&= \big[B_1^d, \tilde{C}^d, H, \tilde{C}^{d\prime}, B_1^{d\prime} \big] \setminus \big(\big[\tilde{C}^d, H\big) \cup \big[\tilde{C}^{d\prime}, H\big) \cup \big[B_1^d, B_1^{d\prime}\big] \big), \\
\mathcal{R}_1^d  
	&= \big[O, A_1^d, B_1^d, C^d, D^d \big] \setminus \big( \big[A_1^d, B_1^d\big] \cup \big[C^d, D^d\big] \big), \\ 
\tilde{\mathcal{R}}_1^d 
	&= \big[O, A_1^d, B_1^d, \tilde{C}^d, \tilde{D}^d \big] \setminus \big( \big[A_1^d, B_1^d\big] \cup \big[\tilde{C}^d, \tilde{D}^d\big] \big).
\end{align*}
We recall the sharp single-projection estimates of Kwon and Lee (see Figure~\ref{fig1}(\subref{fig1-2})).

\begin{theorem}[{\cite[Theorems 1.1 and 1.2]{MR3888581}}] \label{t:bessatsu}
Let $d\ge2$. For $1\le p,q\le\infty$ and every positive integer $n$, we have
\begin{equation}\label{e:spec}
\|\Pi_n^d\|_{p\to q} \simeq \begin{cases}
	n^{d(\frac1p-\frac1q)-1} &\text{if} \ \ (\frac1p, \frac1q)\in \mathcal{P}_1^d, \\
	n^{\frac{d-1}{2} (\frac1p-\frac1q)} &\text{if} \ \ (\frac1p, \frac1q)\in \tilde{\mathcal{Q}}_1^d, \\
	n^{\frac{d-1}2-\frac dq} &\text{if} \ \ (\frac1p, \frac1q)\in \tilde{\mathcal{R}}_1^d, \\
	n^{\frac dp-\frac{d+1}2} &\text{if} \ \ (\frac1p, \frac1q)\in \tilde{\mathcal{R}}_1^{d\prime}.
	\end{cases} 
\end{equation}
Furthermore, we have the restricted weak-type estimate
\[	\|\Pi_n^d f\|_{L^{q,\infty}(\mathbb{S}^d)} \lesssim n^\frac{d-1}{d+1} \|f\|_{L^{p,1}(\mathbb{S}^d)}	\]
for $(1/p, 1/q)\in \{B_1^d, B_1^{d\prime}\}$, and the weak-type estimate
\[	\|\Pi_n^d f\|_{L^{q,\infty}(\mathbb{S}^d)} \lesssim n^{\frac{d}{p}-\frac{d+1}2} \|f\|_{L^p(\mathbb{S}^d)}	\]
for $(1/p, 1/q)\in [A_1^{d\prime}, B_1^{d\prime})$.
\end{theorem}

The results in \cite{MR3888581} are stated under the assumption $p\le q$. However, the restriction $p\le q$ in the upper bounds can be removed by H\"older's inequality and duality in the regions $\tilde{\mathcal R}_1^d$ and $\tilde{\mathcal R}_1^{d\prime}$. Moreover, the proofs of the lower bounds in \cite[Theorem 1.1]{MR3888581} do not require the assumption $p\le q$.

By defining 
\[	\alpha_1^d(p,q)= \max \left\{\frac{d-1}{2} \big(\frac{1}{p}-\frac{1}{q} \big), \, \frac{d-1}{2}-\frac {d}{q}, \, \frac {d}{p}-\frac{d+1}{2}, \, d\big(\frac{1}{p}-\frac{1}{q} \big)-1 \right\},	\]
the upper bounds in \eqref{e:spec} can thus be written as 
\begin{equation}\label{e:spec1}
	\|\Pi_n^d f\|_{L^q(\mathbb{S}^d)} \lesssim n^{\alpha_1^d(p,q)} \|f\|_{L^p(\mathbb{S}^d)}.
\end{equation}

For $d\ge3$, the range of exponents covered by Theorem \ref{t:bessatsu} may not be optimal. Indeed, the proof in \cite{MR3888581} relies on Lee's bilinear oscillatory integral estimates \cite{MR2264247}, whereas subsequent advances, notably the sharp $L^q\to L^q$ estimates of Guth, Hickman, and Iliopoulou \cite{MR4047925}, suggest that the admissible range may be further extended. Although we do not pursue such improvements here, we conjecture that \eqref{e:spec1} remains valid whenever
\[	(1/p,1/q)\in \mathcal{P}_1^d\cup\mathcal{Q}_1^d \cup\mathcal{R}_1^d \cup\mathcal{R}_1^{d\prime}.	\]
In the two-dimensional case ($d=2$), we have $\tilde{\mathcal{Q}}_1^2 =\mathcal{Q}_1^2$ and $\tilde{\mathcal{R}}_1^2=\mathcal{R}_1^2$, so Theorem \ref{t:bessatsu} already covers the entire conjectured range.

\subsection{Main estimates for differences with a fixed spectral gap}
To facilitate the statement of our main results, we introduce the following additional notation. For $d\ge 3$, let
\[	A_2^d= \left(\frac{d+3}{2d}, 0\right), \quad B_2^d= \left(\frac{d+3}{2d}, \frac{(d-1)(d-3)}{2d(d+1)} \right),	\]
and we define the following regions in $\mathfrak R$:
\begin{align*}
\mathcal{P}_2^d 
	& = \left\{(x,y)\in \mathfrak{R} \colon x-y\ge \frac{4}{d+1}, \  x>\frac{d+3}{2d}, \ y < \frac{d-3}{2d} \right\} \\
	&= \big[A_2^d, B_2^d, B_2^{d\prime}, A_2^{d\prime},E \big] \setminus \big( \big[A_2^d, B_2^d\big] \cup \big[A_2^{d\prime}, B_2^{d\prime} \big] \big) , \\
\mathcal{Q}_2^d 
	&= \{H\} \cup \left\{(x,y)\in \mathfrak{R} \colon \frac{d-1}{d+1}(1-x)\le y\le \frac{d+1}{d-1}(1-x), \ 0< x-y<\frac{4}{d+1} \right\} \\
	&=\big[B_2^d, C^d, C^{d\prime}, B_2^{d\prime} \big]\setminus \big(\big[C^d, H\big)\cup \big[C^{d\prime}, H\big)\cup \big[B_2^d, B_2^{d\prime}\big]\big), \\
\tilde{\mathcal{Q}}_2^d 
	&= \{H\} \cup \left\{(x,y)\in \mathfrak{R} \colon \frac{d-1}{d+1}(1-x)\le y\le \frac{d+1}{d-1}(1-x), \  x-y< \frac{4}{d+1}, \right.\\
	&\qquad \qquad \qquad \qquad \qquad \left. y-\frac12 <\min \Bigl\{ (d-1) (x-\frac12), \frac{1}{d-1}(x-\frac12) \Bigr\} \right\} \\
	&= \big[B_2^d, \tilde{C}^d, H, \tilde{C}^{d\prime}, B_2^{d\prime} \big] \setminus \big( \big[\tilde{C}^d, H\big)\cup \big[\tilde{C}^{d\prime}, H\big) \cup \big[B_2^d,B_2^{d\prime}\big] \big) , \\
\mathcal{R}_2^d 
	&=\left\{(x,y)\in \mathfrak{R} \colon y\le \frac{d-1}{d+1}(1-x), \ x< \frac{d+3}{2d}, \  y<\frac{d-1}{2d} \right\} \\
	&= \big[O, A_2^d, B_2^d, C^d, D^d \big] \setminus \big( \big[A_2^d, B_2^d\big] \cup \big[C^d, D^d\big] \big), \\
\tilde{\mathcal{R}}_2^d 
	&= \left\{(x,y)\in \mathfrak{R} \colon y\le \frac{d-1}{d+1}(1-x), \ x< \frac{d+3}{2d}, \  y<\frac{d}{2(d+2)} \right\}\\
	&= \big[O, A_2^d, B_2^d, \tilde{C}^d, \tilde{D}^d \big] \setminus \big( \big[A_2^d, B_2^d\big] \cup \big[\tilde{C}^d, \tilde{D}^d\big] \big).
\end{align*}
When $d=3$, we have $A_2^3=B_2^3=E$, so that $\mathcal P_2^3=\emptyset$. The remaining regions simplify as follows:
\begin{align*}
	\mathcal{Q}_2^3 &=\big[C^3, C^{3\prime}, E\big] \setminus \big(\big[C^3, H\big)\cup \big[C^{3\prime}, H\big)\cup \{E\} \big),\\
	\tilde{\mathcal{Q}}_2^3 &= \big[\tilde{C}^3, H, \tilde{C}^{3\prime}, E \big]\setminus \big( \big[\tilde{C}^3, H\big)\cup \big[\tilde{C}^{3\prime}, H\big)\cup \{E\} \big), \\
	\mathcal{R}_2^3 &= \big[ O,E,C^3,D^3 \big] \setminus \big( \big[C^3, D^3 \big]\cup \{E\} \big), \\
	\tilde{\mathcal{R}}_2^3 &= \big[ O,E,\tilde{C}^3,\tilde{D}^3 \big] \setminus \big( \big[\tilde{C}^3, \tilde{D}^3 \big]\cup \{E\} \big).
\end{align*}

\begin{figure}[htbp]
\centering
\captionsetup{font=footnotesize} 
\begin{subfigure}[b]{0.48\textwidth}
        \centering
        \begin{tikzpicture} [scale=0.55] \scriptsize 
            \draw [<->] (0,10.7)node[above]{$1/q$}--(0,0) node[below left]{$O$}--(10.7,0) node[right]{$1/p$};
            \draw (0,10)node[left]{$F$}--(10,10)--(10,0) node[below]{$E$};
            \draw [dash pattern={on 2pt off 1pt}] (0,50/12)--(50/12,50/12)--(10-50/12,10-50/12)--(10-50/12,10);
	\draw (50/12,50/12)--(30/4, 50/28)--(10-50/28,10-30/4)--(10-50/12,10-50/12); 
 	\draw [dash pattern={on 2pt off 1pt}] (30/4,0)--(30/4, 50/28);
	\draw [dash pattern={on 2pt off 1pt}] (10, 10-30/4)--(10- 50/28, 10-30/4);
           \filldraw[black] (5,5) circle (2pt) node[above left]{$H$};
	\draw[fill=white, draw=black] (30/4,0) circle (2pt) node[below]{$A_2^d$};
	\draw[fill=white, draw=black] (30/4, 50/28) circle (2pt) node[left]{$B_2^d$};
            \draw[fill=white, draw=black] (50/12,50/12) circle (2pt) node[above]{$C^d$};
            \draw[fill=white, draw=black] (0, 50/12) circle (2pt)node[left]{$D^d$};
	\draw[fill=white, draw=black] (10- 50/28, 10-30/4) circle (2pt) node[above right]{$B_2^{d\prime}$};
	\draw[fill=white, draw=black] (10, 10-30/4) circle (2pt) node[right]{$A_2^{d\prime}$};
            \draw[fill=white, draw=black] (10-50/12,10) circle (2pt) node[above]{$D^{d\prime}$};
            \draw[fill=white, draw=black] (10-50/12,10-50/12) circle (2pt) node[right]{$C^{d\prime}$};
	\draw (8.8, 1.2) node{$\mathcal{P}_2^d$};
	\draw (6.4, 3.6) node{$\mathcal{Q}_2^d$};
	\draw (3.5, 2) node{$\mathcal{R}_2^d$};
	\draw (8, 6.5) node{$\mathcal{R}_2^{d\prime}$};
        \end{tikzpicture}
        \caption{Conjectured range of sharp bounds} 
        \label{fig2-1}
    \end{subfigure}
    \hfill 
    \begin{subfigure}[b]{0.48\textwidth}
        \centering
\begin{tikzpicture} [scale=0.55]\scriptsize
	\path [fill=lightgray] (0,0)--(0,60/16)--(38/8, 60/16)--(5,5)--(10-60/16,10-38/8)--(10-60/16,10)--(10,10)--(10,0)--(0,0); 
	\draw [<->] (0,10.7)node[above]{$1/q$}--(0,0) node[below left]{$O$}--(10.7,0) node[right]{$1/p$};
	\draw (0,10)node[left]{$F$}--(10,10)--(10,0) node[below]{$E$};
	\draw [dash pattern={on 2pt off 1pt}] (0,60/16)--(38/8, 60/16)--(5,5)--(10-60/16,10-38/8)--(10-60/16,10);
	\draw (0,10)--(10,10)--(10,0);
	\draw [dash pattern={on 2pt off 1pt}] (0,50/12)--(50/12,50/12)--(10-50/12,10-50/12)--(10-50/12,10);
	\draw [dash pattern={on 2pt off 1pt}] (50/12,50/12)--(38/8, 60/16);
	\draw [dash pattern={on 2pt off 1pt}] (10-50/12,10-50/12)--(10-60/16,10-38/8);
	\draw (38/8, 60/16)--(30/4, 50/28);
	\draw (10-60/16, 10-38/8)--(10-50/28,10-30/4);
	\draw [dash pattern={on 2pt off 1pt}] (30/4,0)--(30/4, 50/28);
	\draw (30/4, 50/28)--(10- 50/28, 10-30/4);
	\draw [dash pattern={on 2pt off 1pt}] (10, 10-30/4)--(10- 50/28, 10-30/4);
	\filldraw[black] (5,5) circle (2pt) node[above left]{$H$};
	\draw[fill=white, draw=black] (30/4,0) circle (2pt) node[below]{$A_2^d$};
	\draw[fill=white, draw=black] (30/4, 50/28) circle (2pt) node[left]{$B_2^d$};
	\draw[fill=white, draw=black] (0, 60/16) circle (2pt) node[left]{$\tilde{D}^d$};
	\draw[fill=white, draw=black] (38/8, 60/16) circle (2pt) node[below]{$\tilde{C}^d$};
	\draw[fill=white, draw=black] (10-60/16, 10) circle (2pt) node[above right]{$\tilde{D}^{d\prime}$};
	\draw[fill=white, draw=black] (10-60/16, 10-38/8) circle (2pt) node[right]{$\tilde{C}^{d\prime}$};
	\draw[fill=white, draw=black] (10- 50/28, 10-30/4) circle (2pt) node[above right]{$B_2^{d\prime}$};
	\draw[fill=white, draw=black] (10, 10-30/4) circle (2pt) node[right]{$A_2^{d\prime}$};
	\draw (8.8, 1.2) node{$\mathcal{P}_2^d$};
	\draw (6.4, 3.6) node{$\tilde{\mathcal{Q}}_2^d$};
	\draw (3.5, 1.7) node{$\tilde{\mathcal{R}}_2^d$};
	\draw (8.3, 6.5) node{$\tilde{\mathcal{R}}_2^{d\prime}$};
\end{tikzpicture}
	\caption{Region established in Theorem \ref{t:diff} (shaded)}
	\label{fig2-2} 
    \end{subfigure}
    \caption{Riesz diagrams for the $(1/p,1/q)$-regions of sharp $L^p\to L^q$ bounds for $\Pi_{n+\lambda}^d-\Pi_n^d$, drawn for $d=6$.} 
    \label{fig2}
\end{figure}
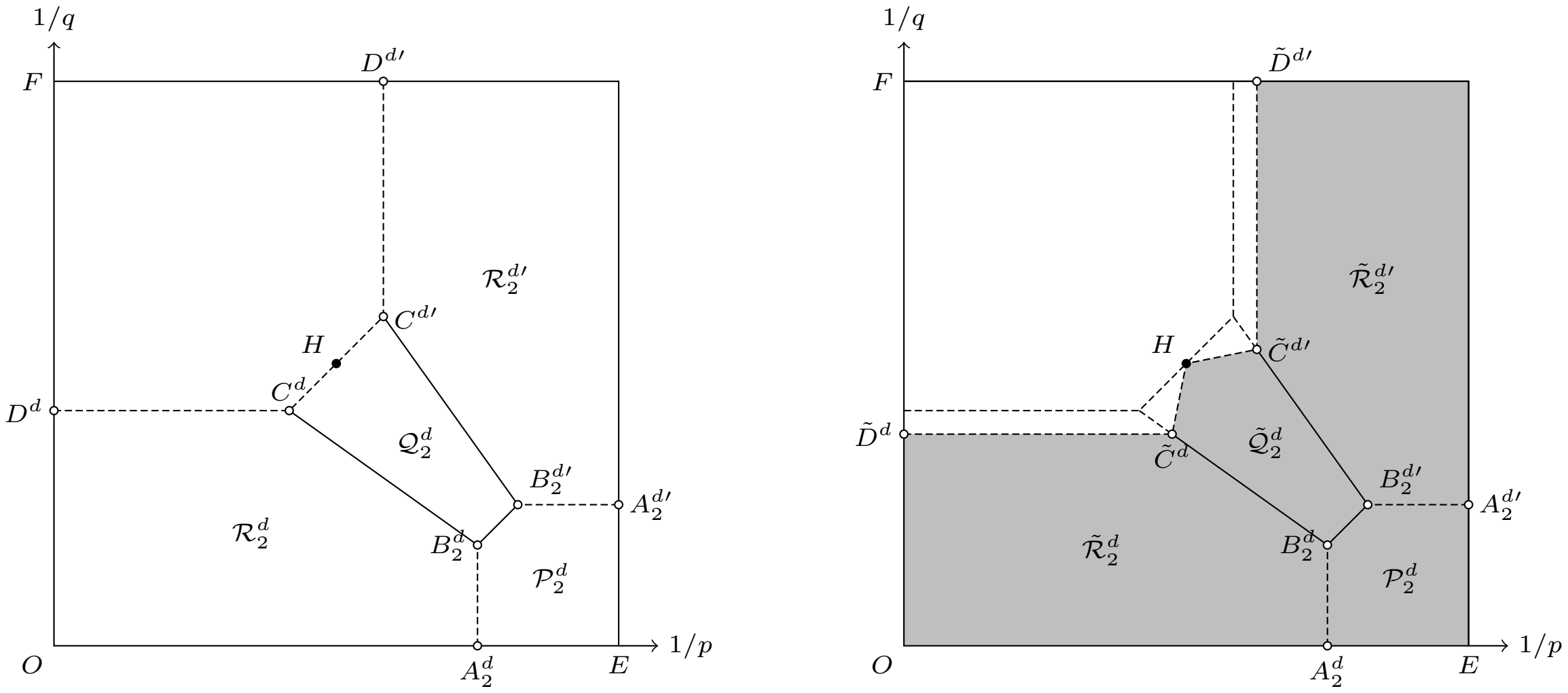

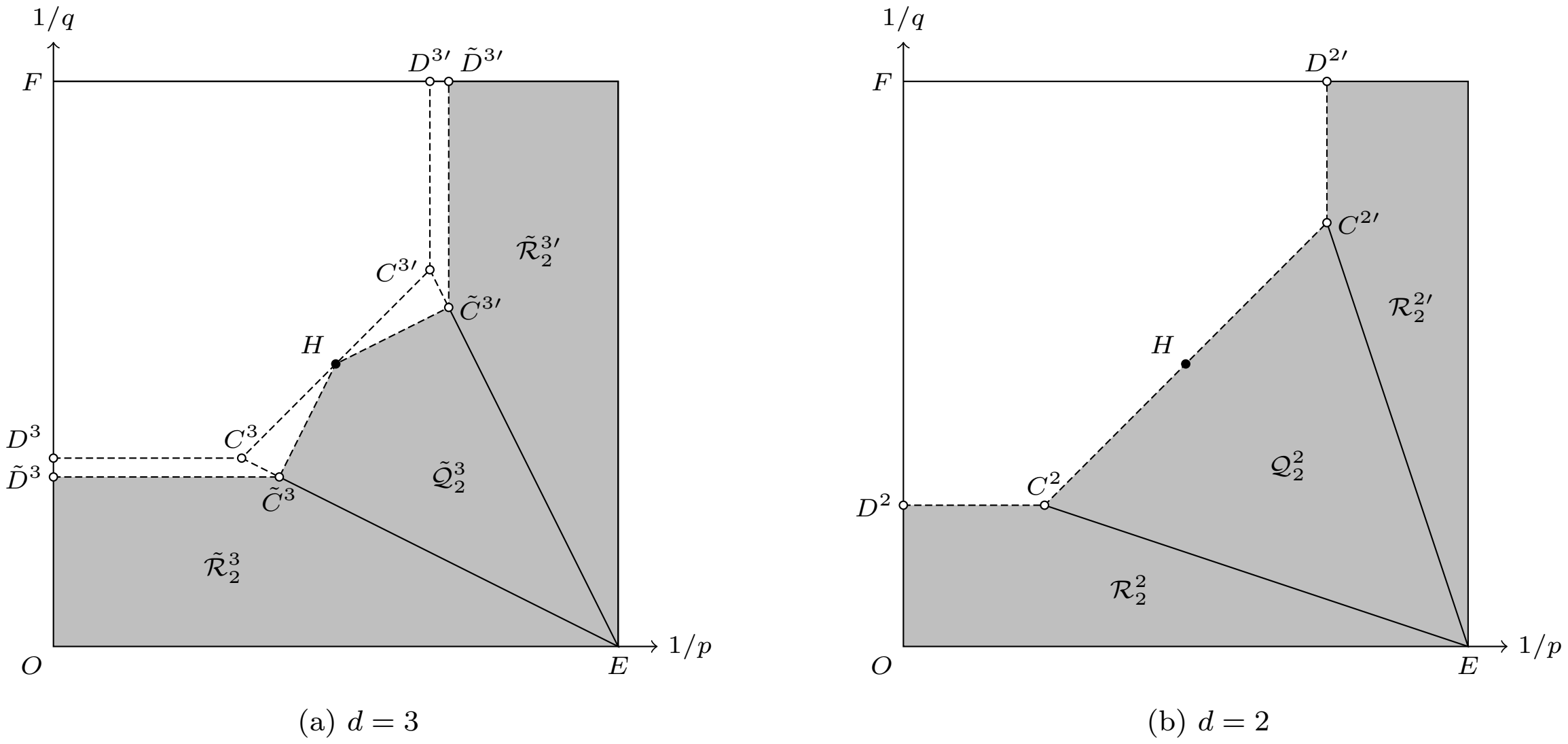
\begin{figure}[htbp]
\centering
\captionsetup{font=footnotesize} 
\begin{subfigure}[b]{0.48\textwidth}
        \centering
        \begin{tikzpicture} [scale=0.55] \scriptsize 
	\path [fill=lightgray] (0,0)--(0,3)--(4, 3)--(5,5)--(7,6)--(7,10)--(10,10)--(10,0)--(0,0); 
	\draw [<->] (0,10.7)node[above]{$1/q$}--(0,0) node[below left]{$O$}--(10.7,0) node[right]{$1/p$};
	\draw (0,10)node[left]{$F$}--(10,10)--(10,0) node[below]{$E$};
	\draw [dash pattern={on 2pt off 1pt}] (0,3)--(4, 3)--(5,5)--(10-3,10-4)--(10-3,10);
	\draw (0,10)--(10,10)--(10,0);
	\draw [dash pattern={on 2pt off 1pt}] (0,10/3)--(10/3,10/3)--(10-10/3,10-10/3)--(10-10/3,10);
	\draw [dash pattern={on 2pt off 1pt}] (10/3,10/3)--(4, 3);
	\draw [dash pattern={on 2pt off 1pt}] (10-10/3,10-10/3)--(10-3,10-4);
	\draw (4, 3)--(10, 0)--(7,6);
	\filldraw[black] (5,5) circle (2pt) node[above left]{$H$};
	\draw[fill=white, draw=black] (10/3,10/3) circle (2pt) node[above]{$C^3$};
	\draw[fill=white, draw=black] (4,3) circle (2pt) node[below]{$\tilde{C}^3$};
	\draw[fill=white, draw=black] (0, 10/3) circle (2pt)node[above left]{$D^3$};
	\draw[fill=white, draw=black] (0, 3) circle (2pt)node[left]{$\tilde{D}^3$};
	\draw[fill=white, draw=black] (10-10/3,10) circle (2pt)node[above]{$D^{3\prime}$};
	\draw[fill=white, draw=black] (10-3, 10) circle (2pt) node[above right]{$\tilde{D}^{3\prime}$};
	\draw[fill=white, draw=black] (10-10/3,10-10/3) circle (2pt) node[left]{$C^{3\prime}$};
	\draw[fill=white, draw=black] (10-3, 10-4) circle (2pt) node[right]{$\tilde{C}^{3\prime}$};
	\draw (7, 3) node{$\tilde{\mathcal{Q}}_2^3$};
	\draw (3, 1.4) node{$\tilde{\mathcal{R}}_2^3$};
	\draw (8.6, 7) node{$\tilde{\mathcal{R}}_2^{3\prime}$};
        \end{tikzpicture}
        \caption{$d=3$} 
        \label{fig3-1}
    \end{subfigure}
    \hfill 
    \begin{subfigure}[b]{0.48\textwidth}
        \centering
	\begin{tikzpicture} [scale=0.55]\scriptsize
	\path [fill=lightgray] (0,0)--(0,10/4)--(10/4, 10/4)--(10-10/4,10-10/4)--(10-10/4,10)--(10,10)--(10,0)--(0,0); 
	\draw [<->] (0,10.7)node[above]{$1/q$}--(0,0) node[below left]{$O$}--(10.7,0) node[right]{$1/p$};
	\draw (0,10)node[left]{$F$}--(10,10)--(10,0) node[below]{$E$};
	\draw [dash pattern={on 2pt off 1pt}] (0,10/4)--(10/4,10/4)--(10-10/4,10-10/4)--(10-10/4,10);
	\draw (10/4,10/4)--(10, 0)--(10-10/4,10-10/4);
	\filldraw[black] (5,5) circle (2pt) node[above left]{$H$};
	\draw[fill=white, draw=black] (10/4,10/4) circle (2pt) node[above]{$C^2$};
	\draw[fill=white, draw=black] (0, 10/4) circle (2pt)node[left]{$D^2$};
	\draw[fill=white, draw=black] (10-10/4,10) circle (2pt) node[above]{$D^{2\prime}$};
	\draw[fill=white, draw=black] (10-10/4,10-10/4) circle (2pt) node[right]{$C^{2\prime}$};
	\draw (6.8, 3.2) node{$\mathcal{Q}_2^2$};
	\draw (4, 1) node{$\mathcal{R}_2^2$};
	\draw (9, 6) node{$\mathcal{R}_2^{2\prime}$};
	\end{tikzpicture}
	\caption{$d=2$}
	\label{fig3-2} 
    \end{subfigure}
    \caption{Regions established in Theorem \ref{t:diff} for $d=2,3$} 
    \label{fig3}
\end{figure}

The two-dimensional case ($d=2$) requires separate treatment; here, we set $\mathcal{P}_2^2=\emptyset$ and   define
\begin{align*}
	\mathcal{Q}_2^2 &=\tilde{\mathcal{Q}}_2^2 =\big[C^2, C^{2\prime}, E\big] \setminus \big(\big[C^2, H\big)\cup \big[C^{2\prime}, H\big) \big),\\
	\mathcal{R}_2^2 &=\tilde{\mathcal{R}}_2^2 = \big[ O,E,C^2,D^2 \big] \setminus \big[C^2, D^2 \big].
\end{align*}
As in the previous subsection, these regions are illustrated in Figures \ref{fig2} and \ref{fig3}. With this notation, we can now state our main result.

\begin{theorem}\label{t:diff}
Let $d\ge2$ and let $\lambda$ be a fixed positive even integer. For $1\le p,q\le\infty$ and every positive integer $n$, we have
\begin{equation}\label{e:diff}
\|\Pi_{n+\lambda}^{d}-\Pi_n^{d}\|_{p\to q} \lesssim  \begin{cases}
	n^{d(\frac1p-\frac1q)-2} &\text{if} \ \ (\frac1p, \frac1q)\in \mathcal{P}_2^d, \\
	n^{\frac{d-1}{2} (\frac1p-\frac1q)} &\text{if} \ \ (\frac1p, \frac1q)\in \tilde{\mathcal{Q}}_2^d, \\
	n^{\frac{d-1}2-\frac dq} &\text{if} \ \ (\frac1p, \frac1q)\in \tilde{\mathcal{R}}_2^d, \\
	n^{\frac dp-\frac{d+1}2} &\text{if} \ \ (\frac1p, \frac1q)\in \tilde{\mathcal{R}}_2^{d\prime}.
\end{cases} 
\end{equation}
When $d=3$, we also have
\begin{equation}\label{e:diff3}
	\|\Pi_{n+\lambda}^{3}-\Pi_n^{3}\|_{1\to \infty} \lesssim n.
\end{equation}
The powers of $n$ in \eqref{e:diff} and \eqref{e:diff3} are optimal. 

Furthermore, when $d\ge4$, we have the restricted weak-type estimate
\begin{equation}\label{e:rwk}
	\|(\Pi_{n+\lambda}^d -\Pi_n^d) f\|_{L^{q,\infty}(\mathbb{S}^d)} \lesssim n^\frac{2(d-1)}{d+1} \|f\|_{L^{p,1}(\mathbb{S}^d)}
\end{equation}
for $(1/p,1/q)\in\{B_2^d,B_2^{d\prime}\}$, and the weak-type estimate
\begin{equation}\label{e:wk}
	\|(\Pi_{n+\lambda}^d-\Pi_n^d) f\|_{L^{q,\infty}(\mathbb{S}^d)} \lesssim n^{\frac{d}{p}-\frac{d+1}2} \|f\|_{L^p(\mathbb{S}^d)}
\end{equation}
for $(1/p,1/q)\in[A_2^{d\prime},B_2^{d\prime})$. The implicit constants may depend on $d$, $\lambda$, $p$, $q$, but are independent of $n$.
\end{theorem}

The endpoint estimates \eqref{e:rwk} and \eqref{e:wk} cannot be strengthened to strong-type estimates while preserving the powers of $n$. In fact, the corresponding strong-type estimates fail for every fixed positive integer $\lambda$, regardless of its parity. The underlying obstruction is closely related to the boundedness properties of Bochner--Riesz operators of negative order. Indeed, a rescaling argument, analogous to that in \cite[Lemma 4.2]{MR3888581}, shows that such an improvement would imply the $L^p\to L^q$ boundedness of the Bochner--Riesz operator of order $-2$, contradicting known necessary conditions. More precisely, we have the following.

\begin{prop}\label{p:endpoint_strong}
Let $d\ge4$ and let $\lambda$ be a fixed positive integer. Then
\[	\sup_{n\ge1} n^{-d(\frac1p-\frac1q)+2} \|\Pi_{n+\lambda}^d-\Pi_n^d\|_{p\to q} =\infty	\]
whenever $(1/p,1/q)\in [A_2^d,B_2^d] \cup [A_2^{d\prime}, B_2^{d\prime}]$.
\end{prop}

By defining
\begin{equation}\label{e:power}
	\alpha_2^d(p,q)= \max \left\{\frac{d-1}{2} \big(\frac1p-\frac1q \big), \, \frac{d-1}2-\frac dq, \, \frac dp-\frac{d+1}2, \, d\big(\frac1p-\frac1q \big)-2 \right\}, 
\end{equation}
the estimate \eqref{e:diff} can be compactly restated as 
\begin{equation}\label{e:diff1}
	\|(\Pi_{n+\lambda}^{d}-\Pi_n^{d})f\|_{L^q(\mathbb{S}^d)} \lesssim n^{\alpha_2^d(p,q)} \|f\|_{L^p(\mathbb{S}^d)}.
\end{equation}
For $d\ge 3$, we conjecture that \eqref{e:diff1} holds whenever
\[	(1/p,1/q)\in\mathcal{P}_2^d\cup\mathcal{Q}_2^d \cup\mathcal{R}_2^d\cup\mathcal{R}_2^{d\prime}.	\]
When $d=3$, the point $E$ is not included in the above union, but the estimate at $E$ is given by \eqref{e:diff3}. When $d=2$, the entire range is already covered by Theorem \ref{t:diff}.

The exponents $\alpha_1^d(p,q)$ and $\alpha_2^d(p,q)$ differ only in the last term of the maximum, where $d(1/p-1/q)-1$ is replaced by $d(1/p-1/q)-2$. In particular, for $d\ge4$ and $(1/p,1/q)\in\mathcal P_2^d$, cancellation yields a gain of one full power of $n$ over the single-projection estimate. When $p=q=2$, the orthogonality of the projections gives
\[	\|\Pi_{n+\lambda}^d-\Pi_n^d\|_{2\to2} =\|\Pi_n^d\|_{2\to2}=1.	\]
In contrast, the improvement near $(p,q)=(1,\infty)$ arises from cancellation between the two projection kernels. The assumption that $\lambda$ is even is essential for this improvement. In fact, as we show in Section \ref{sec:odd}, when $\lambda$ is odd, no improvement over the estimates for a single projection is possible for any pair $(p,q)$.

The shifted square-root operator
\[	\sqrt{-\Delta_{\mathbb S^d}+\frac{(d-1)^2}{4}}	\]
has eigenvalues $n+(d-1)/2$, $n=0,1,2,\ldots$, with corresponding eigenspaces $\mathcal H_n^d$. Thus, $\Pi_{n+\lambda}^d-\Pi_n^d$ is the difference of two spectral projections of this operator whose corresponding eigenvalues are separated by the fixed gap $\lambda$.

Estimates for spectral projections onto shrinking windows depend on the geometry of the underlying manifold (see, for example, \cite{MR3302640}). On the round sphere, a sufficiently narrow window centered at $n+(d-1)/2$ contains no other eigenvalue, so the associated spectral projection is exactly $\Pi_n^d$. Our estimates show that subtracting a second projection at a fixed even spectral gap yields a gain through cancellation.

The direct motivation for Theorem \ref{t:diff} comes from Carleman inequalities of the form
\[	\||x|^{-\tau}u\|_{L^q(\mathbb R^d)} \le C \||x|^{-\tau}\Delta^k u\|_{L^p(\mathbb R^d)}, \quad u\in C_0^\infty(\mathbb R^d\setminus\{0\}),	\]
where $1/p-1/q=2k/d$ and the constant $C$ is uniform for $\tau$ in a suitable admissible set of parameters tending to infinity. Such inequalities were first established by Jerison and Kenig \cite{MR794370} for every integer $1\le k<d/2$ in the case $1/p+1/q=1$, using analytic interpolation. Their work was motivated by the strong unique continuation property (SUCP) for Schr\"odinger operators $-\Delta+V$ with unbounded potentials $V$. Later, Jerison \cite{MR865834} provided an alternative proof for the case $k=1$ by utilizing Sogge's sharp estimates for spherical harmonic projections \cite{MR835795}. Subsequently, Kwon and Lee \cite{MR3888581} obtained new Carleman inequalities by extending these sharp estimates, thereby enlarging the range of function spaces in which the SUCP for $-\Delta+V$ holds. While this expansion overlaps partially with Stein's earlier work \cite{Stein1985}, neither result implies the other. 

The Carleman estimates with exponential weights in \cite{JKL2024} motivate the question of whether sharp estimates for spherical harmonic projections can also be used to study the SUCP for higher-order Schr\"odinger operators $(-\Delta)^k+V$, as in the second-order case \cite{MR865834,MR3888581}. In fact, sharp estimates for both individual spherical harmonic projections and their differences play an essential role in our approach to this problem. We defer a detailed discussion of this application to a separate paper currently in preparation.

Throughout this paper, we use the notation $A\lesssim B$ for nonnegative quantities $A$ and $B$ if $A\le CB$ for some constant $C>0$ independent of the relevant variables. We write $A\simeq B$ if both $A\lesssim B$ and $B\lesssim A$ hold. The notation $A\lesssim_\alpha B$ indicates that the implicit constant may depend on $\alpha$.

\section{Preliminaries}\label{sec_prelim}
\subsection{The kernel and its asymptotics}
The kernel of $\Pi_n^d$ is zonal and can be expressed in terms of the Jacobi polynomials $P_n^{(\alpha, \beta)}$. More precisely,  
\begin{equation}\label{e:zon_conv}
	\Pi_n^{d} f(\zeta) = \int_{\mathbb{S}^d} \mathbf{Z}_n^d(\zeta\cdot\xi) f(\xi) \, d\sigma(\xi),	
\end{equation}
where 
\begin{equation}\label{e:zonal}
	\mathbf{Z}_n^d(t)=\frac{\Gamma(d/2)}{\sigma(\mathbb S^d)\Gamma(d)} \frac{(2n+d-1) \Gamma(n+d-1)}{\Gamma(n+ d/2)}P_n^{(\frac{d-2}2, \frac{d-2}2)} (t), \quad -1\le t\le 1.
\end{equation} 
Note that $\mathbf{Z}_0^d(t)=\frac1{\sigma(\mathbb S^d)}$, so $\Pi_0^d f(\zeta)$ simply represents the spherical average of $f$ over $\mathbb S^d$. Unless otherwise stated, we assume throughout that $d\ge 2$ and restrict our attention to $n\ge1$. 

The Jacobi polynomials satisfy the symmetry relation $P_n^{(\alpha, \beta)}(-z)=(-1)^n P_n^{(\beta, \alpha)}(z)$, which, together with \eqref{e:zonal}, implies that 
\begin{equation}\label{e_sym}
	\mathbf{Z}_n^d (-\zeta\cdot \xi) = (-1)^n \mathbf{Z}_n^d (\zeta\cdot\xi).
\end{equation}
To proceed, we recall the asymptotic expansion of the Jacobi polynomials due to Frenzen and Wong. 
\begin{theorem}[{\cite[Main Theorem]{Frenzen1985}}] \label{t:FrWo}
Let $m\ge1$ be an integer, and assume that $\alpha>-1/2$, $\alpha-\beta>-2m$, and $\alpha+\beta\ge-1$. Then, for $0<\theta<\pi$, we have
\[	P^{(\alpha, \beta)}_n(\cos\theta) = \frac{\Gamma(n+\alpha+1)}{\Gamma(n+1)} \left( \sin\frac{\theta}{2} \right)^{-\alpha} \left( \cos\frac{\theta}{2} \right)^{-\beta} \left( \frac\theta{\sin\theta} \right)^\frac{1}{2}  \left[ \sum_{l=0}^{m-1} A_l(\theta) \frac{J_{\alpha+l}(N\theta)}{N^{\alpha+l}} +\theta^\alpha O(N^{-m}) \right],	\]
where $N=n+(\alpha+\beta+1)/2$ and $J_\nu$ denotes the Bessel function of the first kind of order $\nu$. The coefficients $A_l(\theta)$ are analytic functions on $[0,\pi)$ that are independent of $n$, with $A_0(\theta)=1$. Furthermore, the $O$-term is uniform for $\theta\in [0,\pi-\varepsilon]$ for any fixed $\varepsilon>0$.
\end{theorem}
By combining \eqref{e:zonal} with Theorem \ref{t:FrWo}, we obtain the following asymptotic expansion:
\begin{equation}\label{e:asymp}
\begin{aligned}
\mathbf{Z}_n^d (\cos\theta) 
	&= \frac{2\Gamma(d/2)}{\sigma(\mathbb{S}^d)\Gamma (d)} \frac{N\Gamma(n+d-1)}{\Gamma(n+1)} \left(\sin\frac\theta2 \cos\frac\theta2\right)^{-\frac {d-2}2} \left(\frac\theta{\sin\theta}\right)^\frac12    \\
	&\qquad \times \left[\sum_{l=0}^{m-1}A_l(\theta)N^{-\frac{d-2}2 -l} J_{\frac{d-2}2+l}(N\theta) +\theta^\frac{d-2}2 O(N^{-m}) \right], 
\end{aligned}
\end{equation}
where 
\[	N=n+\frac{d-1}2.	\]

\subsection{Estimates for oscillatory integral operators}
As observed in \cite{MR835795,MR3888581}, sharp bounds for $\|\Pi_n^d\|_{p\to q}$ are closely related to decay estimates for Carleson--Sj\"olin-type oscillatory integral operators. Let $L\ge1$, and let $\varphi$ and $a$ be smooth functions on $\mathbb R^d\times\mathbb R^{d-1}$, where $\varphi$ is real-valued and $a$ is compactly supported. We define the operator $T_L$ by 
\[	T_Lf(x) = \int_{\mathbb{R}^{d-1}} e^{iL\varphi(x,y)} a(x,y) f(y)dy .	\]
Assume that on the support of $a$, the phase function $\varphi$ satisfies
\begin{equation}\label{rk1}
	\operatorname{rank}\nabla^2_{xy}\varphi = d-1,
\end{equation}
and that for the unique direction $v\in \mathbb S^{d-1}/\{\pm 1\}$ satisfying $\nabla_y(v\cdot \nabla_x\varphi)=0$, we have 
\begin{equation}\label{rk2}
	\operatorname{rank}\nabla_y^2(v\cdot \nabla_x\varphi)=d-1.
\end{equation}
Here, in the expressions $\nabla_y(v\cdot \nabla_x\varphi)$ and $\nabla_y^2(v\cdot \nabla_x\varphi)$, the derivatives act only on the phase function $\varphi$, treating $v$ as a fixed vector. Geometrically, conditions \eqref{rk1} and \eqref{rk2} assert that, for each $x$, the map $y\mapsto\nabla_x\varphi(x,y)$ parametrizes an immersed hypersurface with nonvanishing Gaussian curvature. The following foundational result was established by Stein \cite{Stein1986} (see also \cite{MR1232192}).
\begin{theorem}
Assume that the phase function $\varphi$ satisfies the rank conditions \eqref{rk1} and \eqref{rk2} on the support of $a$. If $\frac{1}{q}\le \frac{d-1}{d+1}(1-\frac{1}{p})$ and $q\ge \frac{2(d+1)}{d-1}$, then we have the bound
\[	\Vert{}T_L f\Vert{}_{L^q(\mathbb{R}^d)} \lesssim L^{-\frac{d}{q}}\Vert{}f\Vert{}_{L^p(\mathbb{R}^{d-1})}.	\]
\end{theorem}

In the two-dimensional case ($d=2$), H\"ormander \cite{Hoermander1973} established the validity of this estimate in the optimal range $1/q \le (1-{1}/{p})/3$ and $q>4$. In higher dimensions, however, Bourgain \cite{Bourgain1991} demonstrated that for any odd $d \ge 3$, the bound generally fails when $q < {2(d+1)}/(d-1)$. 

On the other hand, Lee \cite{MR2264247} showed that the range of admissible exponents can be improved under an additional geometric assumption:
\begin{equation}\label{pcss}\text{the surface } y \mapsto \nabla_x\varphi(x,y) \text{ has } d-1 \text{ principal curvatures of the same sign.}\end{equation}
This condition is equivalent to requiring the Hessian matrix $\nabla_y^2(v\cdot \nabla_x\varphi)$ to be either positive or negative definite. 

Combining Lee's result with the $\epsilon$-removal technique in \cite{Blair2015} and a summation argument, one obtains the same estimate under assumption \eqref{pcss} with the weaker restriction $q>2(d+2)/d$ (see \cite[Theorem 1.4]{MR3888581}). This improved threshold is sharp when $d=3$.

Using polynomial partitioning, Guth, Hickman, and Iliopoulou \cite{MR4047925} obtained sharp diagonal estimates under the positive-definite curvature condition \eqref{pcss}. More recently, Ballesta-Yag\"ue, Hickman, and Roy \cite[Corollary~1.10]{BHR2026} established the sharp universal range of off-diagonal estimates in odd dimensions for each prescribed signature of the curvature form. Both results allow an arbitrarily small power loss. 

For the proof of our upper bounds, we use the estimate derived above from Lee's bilinear theorem in the following quantitative form. It follows from \cite[Theorem 3.3 and Remark 3.4]{Blair2015} and the summation and interpolation arguments in \cite[pp.~38--39]{MR3888581} that the estimates are uniform for families of phases and amplitudes with uniform $C^\infty$ bounds, provided that the phases satisfy the nondegeneracy conditions \eqref{rk1}--\eqref{pcss} uniformly and the amplitudes are supported in a fixed compact set $K$.

Furthermore, for amplitudes supported in $K$, the dependence of the implicit constant on the amplitude can be made explicit in terms of a finite-order $C^M$-norm. More precisely, suppose that all amplitudes are supported in $K$, and that the phases satisfy the uniform smoothness and nondegeneracy assumptions on a common open neighborhood $U$ of $K$. Then we have
\begin{equation}\label{e:osc-quant}
\|T_Lf\|_{L^q(\mathbb R^d)} 
	\le C L^{-d/q}\|a\|_{C^M} \|f\|_{L^p(\mathbb R^{d-1})}
\end{equation}
for any integer $M>2d-1$, where $C$ is independent of $L$ and $a$ and is uniform over the family of phases.

To see this, we use a standard Fourier series argument (see \cite[Lemma 2.8]{MR4076079} and \cite[Lemma 2.1]{Tao1999}). Choose a fixed cutoff $\chi\in C_0^\infty(U)$ such that $\chi=1$ on $K$. By expanding $a$ into a Fourier series on a cube $[-R,R]^{2d-1}$ containing $\operatorname{supp}\chi$ in its interior, we may write
\[	a(x,y)=\chi(x,y) \sum_{k,\ell}c_{k,\ell} e^{i\frac{\pi}{R}(k\cdot x+\ell\cdot y)},	\]
and the Fourier coefficients satisfy
\[	\sum_{k,\ell}|c_{k,\ell}|\lesssim \|a\|_{C^M}.	\]
Applying the uniform estimate with amplitude $\chi$ to each term and using the invariance of Lebesgue norms under modulation, we obtain \eqref{e:osc-quant}.

We now turn to the rescaled geodesic phase arising from a local parametrization of the sphere. The next two lemmas give quantitative versions of \cite[Lemmas 2.2 and 2.3]{MR3888581}. We begin with an elementary approximation for the inverse cosine function.
\begin{lemma}\label{l:psieps}
Let $I$ be a compact interval contained in $(0,\infty)$. For sufficiently small $\varepsilon>0$, define
\[	\psi_\varepsilon(\theta)=\varepsilon^{-1}\arccos(1-\varepsilon^2\theta), \quad \theta\in I.	\]
Then, for every nonnegative integer $k$,
\[	\|\psi_\varepsilon-\sqrt{2\theta}\|_{C^k(I)} \lesssim_{k, I} \varepsilon^2.	\]
In particular, $\psi_\varepsilon$ converges to $\sqrt{2\theta}$ in $C^\infty(I)$ as $\varepsilon\to0$.
\end{lemma}

\begin{proof}
Recall that
\[	\arccos(1-t)=2\arcsin\sqrt{t/2},\quad 0\le t\le 2.	\]
Define
\[	F(t)=\begin{cases}
\displaystyle\frac{\arcsin\sqrt{t/2}}{\sqrt{t/2}} &\text{if} \ \  0<t\le 2,\\
1 &\text{if} \ \ t=0.
\end{cases}	\]
Since
\[	\frac{\arcsin z}{z}=\sum_{n=0}^\infty \frac{(2n)!}{2^{2n}(n!)^2(2n+1)}z^{2n}=1+\frac{z^2}{6}+\cdots, \quad -1<z<1,	\]
the function $F$ admits a real-analytic extension to a neighborhood of $t=0$.

Thus, we may write
\[	\psi_\varepsilon(\theta)=\sqrt{2\theta}\,F(\varepsilon^2\theta).	\]
For every integer $l\ge1$, the chain rule gives
\[	\frac{d^l}{d\theta^l}F(\varepsilon^2\theta)=\varepsilon^{2l}F^{(l)}(\varepsilon^2\theta).	\]
Since $F$ is smooth near the origin and $F(0)=1$, the mean value theorem and the chain rule imply that
\[	\|F(\varepsilon^2\cdot)-1\|_{C^k(I)}\lesssim_{k, I} \varepsilon^2	\]
for every nonnegative integer $k$. Finally, since $\sqrt{2\theta}$ is smooth on $I$, the Leibniz rule yields
\[	\|\psi_\varepsilon-\sqrt{2\theta}\|_{C^k(I)} =\bigl\|\sqrt{2\theta} \bigl(F(\varepsilon^2\theta)-1\bigr) \bigr\|_{C^k(I)}\lesssim_{k, I}\varepsilon^2.	\]
This completes the proof.
\end{proof}

Using the preceding lemma, we next show that the rescaled spherical distance converges to the Euclidean distance in $C^\infty$ on compact sets away from the diagonal.
\begin{lemma}\label{l:pconv}
Let $K$ be a compact subset of $\{(x,y)\in \mathbb R^d \times \mathbb R^d\colon x\ne y\}$. For sufficiently small $\varepsilon>0$, define
\begin{equation}\label{e_phase}
	\phi_\varepsilon(x,y) = \varepsilon^{-1} \arccos \bigl(\varepsilon^2 x\cdot y+\sqrt{(1-\varepsilon^2|x|^2)(1-\varepsilon^2|y|^2)}\bigr).
\end{equation}
Then, for every nonnegative integer $k$,
\[	\|\phi_\varepsilon-|x-y|\|_{C^k(K)} \lesssim_{k,K}\varepsilon^2.	\]
In particular, $\phi_\varepsilon$ converges to $|x-y|$ in $C^\infty(K)$ as $\varepsilon\to0$.
\end{lemma}

\begin{proof}
Define
\[	\Theta_\varepsilon(x,y) =\frac{1}{\varepsilon^2} \bigl(	1-\varepsilon^2 x\cdot y -\sqrt{(1-\varepsilon^2|x|^2)(1-\varepsilon^2|y|^2)} \bigr)	\]
so that
\[	\phi_\varepsilon(x,y)=\psi_\varepsilon(\Theta_\varepsilon(x,y)),	\]
where $\psi_\varepsilon$ is as in the preceding lemma. Observe that 
\[	\Theta_\varepsilon(x,y)= \frac{|x|^2+|y|^2-\varepsilon^2|x|^2|y|^2}{1+\sqrt{(1-\varepsilon^2|x|^2)(1-\varepsilon^2|y|^2)}}-x\cdot y.	\]

Since $K$ is compact, the right-hand side extends to a smooth function $H(t,x,y)$ of $(t,x,y)$ in a neighborhood of $\{0\}\times K$, where $t=\varepsilon^2$. Since
\[	H(0,x,y)=\frac{|x-y|^2}{2},	\]
the mean value theorem in the parameter $t$, together with the uniform boundedness of the derivatives of $H$ on compact sets, yields
\[	\left\|	\Theta_\varepsilon-\frac{|x-y|^2}{2} \right\|_{C^k(K)}
=\left\|H(\varepsilon^2, x,y)-H(0,x,y) \right\|_{C_{x,y}^k(K)} \lesssim_{k,K}\varepsilon^2	\]
for every nonnegative integer $k$, provided that $\varepsilon>0$ is sufficiently small.

By Lemma~\ref{l:psieps}, we have
\[	\|\psi_\varepsilon(t)-\sqrt{2t}\|_{C^k(I)} \lesssim_{k,I}\varepsilon^2	\]
for every compact interval $I\subset(0,\infty)$. Hence, by the chain rule,
\[	\bigl\| \phi_\varepsilon-\sqrt{2\Theta_\varepsilon} \bigr\|_{C^k(K)} \lesssim_{k,K}\varepsilon^2.	\]
Moreover, since $\Theta_\varepsilon$ converges to $|x-y|^2/2$ in $C^k(K)$ and $|x-y|$ is bounded away from zero on $K$, we obtain
\[	\bigl\| \sqrt{2\Theta_\varepsilon}-|x-y| \bigr\|_{C^k(K)} \lesssim_{k,K}\varepsilon^2.	\]
Combining the last two estimates gives
\[	\|\phi_\varepsilon-|x-y|\|_{C^k(K)} \lesssim_{k,K}\varepsilon^2,	\]
as desired.
\end{proof}

We are now ready to establish the oscillatory integral estimate needed in the sequel. The following lemma extends \cite[Proposition 2.4]{MR3888581} by providing an estimate that remains uniform as the spatial support of the amplitude expands under dyadic rescaling. 

We first introduce some notation. For $x\in\mathbb R^d$ and $R>0$, let 
\[	B^d(x,R)=\{y\in\mathbb R^d:|x-y|<R\}	\]
denote the Euclidean open ball of radius $R$ centered at $x$. For $\omega\in\mathbb S^d$ and $\varepsilon>0$, we write 
\[	\mathbb{B}_{\rho_\varepsilon}^d(\omega,R) 
=\{\eta\in\mathbb S^d: \rho_\varepsilon(\omega,\eta)<R\}	\]
for the open ball of radius $R$ centered at $\omega$ with respect to the rescaled geodesic distance 
\[	\rho_\varepsilon(\omega,\eta) =\varepsilon^{-1}\arccos(\omega\cdot\eta)	\]
on $\mathbb S^d$.

\begin{lemma}\label{l:osc}
Let $d\ge2$ and $\beta\in C_0^\infty([1/2,2])$. There exists $\varepsilon_0>0$, depending only on $d$, such that for every $1\le p\le q\le\infty$ satisfying
\begin{equation}\label{e:bi-lin}
\frac1q\le\frac{d-1}{d+1}\left(1-\frac1p\right), \quad q>\frac{2(d+2)}d,
\end{equation}
there exist an integer $M\ge0$ and a constant $C>0$ for which
\begin{equation}\label{e:osc}
	\left\|\int_{B^d(0,1/\varepsilon)} e^{iL\phi_\varepsilon(x,y)} \beta(\phi_\varepsilon(x,y)) f(y)\,dy \right\|_{L^q_x(B^d(0,1/\varepsilon))} \le CL^{-d/q} \|\beta\|_{C^M([1/2,2])} \|f\|_{L^p(\mathbb R^d)}
\end{equation}
whenever $L\ge1$ and $0<\varepsilon\le\varepsilon_0$.  The integer $M$ and the constant $C$ depend only on $d,p,q$.
\end{lemma}

\begin{proof}
We first establish the estimate under the additional assumption
\[	\operatorname{supp}f\subset B^d(0,10^{-2}).	\]
For such $f$, we observe that the operator  
\[	T_{L,\varepsilon}f(x)
=\int_{B^d(0,1/\varepsilon)} e^{iL\phi_\varepsilon(x,y)}\beta(\phi_\varepsilon(x,y))f(y)\,dy, \quad x\in B^d(0,1/\varepsilon) \]
can be localized to a fixed compact set.

For $|z|<1$, define
\begin{equation}\label{e:para}
	\kappa(z)=(z,\sqrt{1-|z|^2})\in\mathbb S^d.
\end{equation}
Then, for $|x|,|y|<\varepsilon^{-1}$, $\varepsilon\phi_\varepsilon(x,y)$ is the geodesic distance between $\kappa(\varepsilon x)$ and $\kappa(\varepsilon y)$ on $\mathbb S^d$. Since the geodesic distance is bounded below by the Euclidean distance,
\[	\varepsilon\phi_\varepsilon(x,y) \ge|\kappa(\varepsilon x)-\kappa(\varepsilon y)| \ge\varepsilon|x-y|.	\]
Thus,
\begin{equation}\label{lwbdphi}
	\phi_\varepsilon(x,y)\ge|x-y|.
\end{equation}
Since $\operatorname{supp}f\subset B^d(0, 10^{-2})$ and $\operatorname{supp}\beta\subset[1/2,2]$, the integrand can be nonzero only when $|y|\le10^{-2}$ and $|x-y|\le2$. Consequently, $T_{L,\varepsilon}f$ is supported in $B^d(0,5/2)$.

Denoting $U_\varepsilon(z)=\kappa(\varepsilon z)$, we have
\[	|dU_\varepsilon(z)h|^2 =\varepsilon^2|h|^2 +\frac{\varepsilon^4(z\cdot h)^2}{1-\varepsilon^2|z|^2}
\le \frac{\varepsilon^2|h|^2}{1-\varepsilon^2|z|^2}
\le\frac{\varepsilon^2|h|^2}{1-9\varepsilon^2}	\]
for $|z|\le3$, $\varepsilon<1/6$, and $h\in\mathbb R^d$. Thus, the image under $U_\varepsilon$ of the line segment joining $x$ and $y$ has length at most
\[	\int_0^1 |dU_\varepsilon (x+t(y-x))(y-x)| \,dt 
\le \frac{\varepsilon |x-y|}{\sqrt{1-9\varepsilon^2}}.\]
Since the geodesic distance $\varepsilon\phi_\varepsilon(x,y)$ is bounded above by the length of any curve on $\mathbb S^d$ connecting $U_\varepsilon(x)$ and $U_\varepsilon(y)$, we obtain
\begin{equation}\label{upbdphi}
\phi_\varepsilon(x,y) \le\frac{|x-y|}{\sqrt{1-9\varepsilon^2}}
\le(1+6\varepsilon^2)|x-y|
\end{equation}
for all $|x|,|y|\le3$ and $\varepsilon<1/6$. We may assume throughout that $\varepsilon_0< 1/6$.

Consequently, by \eqref{lwbdphi} and \eqref{upbdphi}, $\beta(\phi_\varepsilon(x,y))\ne0$ implies $1/3\le|x-y|\le2$. We may therefore insert fixed smooth compactly supported cutoffs in $x$ and $y$, as well as a cutoff restricting $|x-y|$ to $[1/4,5/2]$, without changing $T_{L,\varepsilon}f$.

By Lemma \ref{l:pconv}, we have
\[	\phi_\varepsilon(x,y)\to|x-y| \quad\text{as} \quad \varepsilon\to0	\]
in $C^k$ on the resulting compact set, for every nonnegative integer $k$. More precisely, the convergence is $O(\varepsilon^2)$ in every $C^k$-norm.

We decompose the localized kernel into finitely many pieces, each supported in a region where $|x_j-y_j|\gtrsim_d|x-y|$ for a fixed $j\in\{1,\ldots,d\}$. Writing
\[	T_{L,\varepsilon} =\sum_{j=1}^dT_{L,\varepsilon}^{(j)},	\]
each $T_{L,\varepsilon}^{(j)}$ has amplitude supported in the region $|x_j-y_j|\gtrsim_d1$. By permuting coordinates, it suffices to consider the case $j=d$.

Write $y=(y',t)$, where $y'\in\mathbb R^{d-1}$ and $t=y_d$, and define
\[	\Phi_{\varepsilon,t}(x,y')=\phi_\varepsilon(x,(y',t)).	\]
The limiting phase is
\[	\Phi_{0,t}(x,y')=|x-(y',t)|.	\]
Set
\[	s=|x-(y',t)|,\quad u=\frac{x-(y',t)}s.	\]
On the support of the localized amplitude, we have $1/4\le s\le 5/2$ and $|x_d-y_d|\gtrsim_d s$, so that $|u_d|\gtrsim_d1$. Then
\[	\nabla_x\Phi_{0,t}(x,y')=u.	\]
We have
\[	\partial_{y'_j}u =-\frac1s(e_j-u_ju),	\]
where $e_j$ is the $j$-th standard basis vector in $\mathbb R^d$. For any $a\in\mathbb R^{d-1}$,
\[	|\nabla_{xy'}^2\Phi_{0,t}(x,y')a|^2 
=\frac1{s^2}\bigl(|a|^2-(a\cdot u')^2\bigr)
\ge\frac{u_d^2}{s^2}|a|^2
\gtrsim_d|a|^2,	\]
where $u'=(u_1,\ldots,u_{d-1})$. Thus, the mixed Hessian has rank $d-1$, with a uniform nondegeneracy bound.

Since $|u|^2=1$, we have
\[	u\cdot\partial_{y'_j}\partial_{y'_k}u
=-\partial_{y'_j}u\cdot\partial_{y'_k}u
=-\frac1{s^2}(\delta_{jk}-u_ju_k).	\]
Thus, at each fixed point, taking $v=u$ as the unit normal direction and treating $v$ as fixed when differentiating, we obtain
\[	\nabla_{y'}^2\bigl(v\cdot\nabla_x\Phi_{0,t}\bigr)
=-\frac1{s^2}\bigl(I_{d-1}-u'u'^{\,T}\bigr).	\]
Since
\[	I_{d-1}-u'u'^{\,T} \ge u_d^2 I_{d-1} \gtrsim_d I_{d-1},	\]
this Hessian is negative definite, uniformly on the support of the localized amplitude.

Thus, $\Phi_{0,t}$ satisfies the Carleson--Sj\"olin rank conditions \eqref{rk1}, \eqref{rk2}, and the positive-definite curvature condition \eqref{pcss}, with uniform nondegeneracy bounds. By Lemma \ref{l:pconv}, $\Phi_{\varepsilon,t}$ converges to $\Phi_{0,t}$ in $C^N$ for every $N$ as $\varepsilon\to0$. Consequently, these conditions remain valid with uniform nondegeneracy bounds for all sufficiently small $\varepsilon$, uniformly in $t$. Moreover, the derivatives of the phases are uniformly bounded to any fixed finite order. In particular, $\varepsilon_0$ can be chosen depending only on the geometric bounds and the fixed localization, independently of $p$ and $q$.

After incorporating the fixed cutoffs, each localized operator can be written as
\[	T_{L,\varepsilon}^{(d)}f(x) =\int_I S_{L,\varepsilon,t}(f(\cdot,t))(x)\,dt,	\]
where $I$ is a fixed bounded interval and
\[	S_{L,\varepsilon,t}g(x) =\int_{\mathbb R^{d-1}} e^{iL\Phi_{\varepsilon,t}(x,y')} a_{\varepsilon,t}(x,y')g(y')\,dy'.	\]
Here, $a_{\varepsilon,t}$ is the product of $\beta(\Phi_{\varepsilon,t})$ and fixed smooth cutoffs.

Fix an admissible pair $(p,q)$. By the uniform bounds and nondegeneracy conditions for the phases established above, the Carleson--Sj\"olin estimate under the positive-definite curvature condition gives
\[	\|S_{L,\varepsilon,t}g\|_{L_x^q} 
\lesssim L^{-d/q} \|a_{\varepsilon,t}\|_{C^M} \|g\|_{L^p_{y'}}	\]
for some sufficiently large integer $M$ depending only on $d,p,q$, with an implicit constant independent of $\varepsilon$, $t$, $L$, and the amplitude.

By the chain rule and the uniform $C^M$ bounds for $\Phi_{\varepsilon,t}$, we have
\[	\|a_{\varepsilon,t}\|_{C^M}
\lesssim \|\beta\|_{C^M([1/2,2])}	\]
uniformly in $\varepsilon$ and $t$. Consequently,
\[	\|S_{L,\varepsilon,t}g\|_{L_x^q}
\lesssim L^{-d/q}\|\beta\|_{C^M([1/2,2])} \|g\|_{L^p_{y'}},	\]
with an implicit constant independent of $\varepsilon$, $t$, $L$, and $\beta$.

By Minkowski's inequality,
\[	\|T_{L,\varepsilon}^{(d)}f\|_{L_x^q}
\le \int_I \|S_{L,\varepsilon,t} (f(\cdot,t))\|_{L_x^q}\,dt
\lesssim L^{-d/q}\|\beta\|_{C^M([1/2,2])} \int_I\|f(\cdot,t)\|_{L^p_{y'}}\,dt.	\]
Applying H\"older's inequality in $t$, we obtain
\[	\int_I\|f(\cdot,t)\|_{L^p_{y'}}\,dt
\le |I|^{1-1/p}\|f\|_{L^p(\mathbb R^d)}.	\]
Summing over the finitely many localized pieces yields
\begin{equation}\label{e:osc-local}
\|T_{L,\varepsilon}f\|_{L_x^q}
\lesssim L^{-d/q}\|\beta\|_{C^M([1/2,2])} \|f\|_{L^p(\mathbb R^d)}
\end{equation}
whenever $\operatorname{supp}f\subset B^d(0,10^{-2})$.

We now pass from the local estimate \eqref{e:osc-local} to a global estimate on the rescaled sphere by combining rotation invariance with a standard bounded-overlap argument. Define the rescaled geodesic distance and measure by
\[	\rho_\varepsilon(\omega,\eta) =\varepsilon^{-1}\arccos(\omega\cdot\eta),
\quad
d\mu_\varepsilon =\varepsilon^{-d}d\sigma.	\]
For a function $G$ on $\mathbb S^d$, let
\[	\mathcal S_{L,\varepsilon}G(\omega)
=\int_{\mathbb S^d} e^{iL\rho_\varepsilon(\omega,\eta)} \beta(\rho_\varepsilon(\omega,\eta)) G(\eta)\,d\mu_\varepsilon(\eta).	\]
We claim that
\begin{equation}\label{e:osc-sphere}
\|\mathcal S_{L,\varepsilon}G\|_{L^q(\mathbb S^d,d\mu_\varepsilon)}
\lesssim L^{-d/q}\|\beta\|_{C^M([1/2,2])} \|G\|_{L^p(\mathbb S^d,d\mu_\varepsilon)}
\end{equation}
whenever $1\le p\le q\le\infty$ satisfies \eqref{e:bi-lin}.

Fix $\delta=1/200$. Choose a maximal $\delta$-separated family of points $\{\omega_k\}$ in $(\mathbb S^d,\rho_\varepsilon)$. By maximality, there exists a measurable partition $\{E_k\}$ of $\mathbb S^d$ such that
\[	E_k\subset \mathbb{B}_{\rho_\varepsilon}^d(\omega_k,\delta).	\]
Moreover, the enlarged balls $\mathbb{B}_{\rho_\varepsilon}^d(\omega_k,3)$ have uniformly bounded overlap. Indeed, since the points $\omega_k$ are $\delta$-separated, the balls $\mathbb{B}_{\rho_\varepsilon}^d(\omega_k,\delta/2)$ are pairwise disjoint. For any $\omega\in\mathbb S^d$, let
\[	\mathcal{I}(\omega) =\{k:\rho_\varepsilon(\omega,\omega_k)<3\}.	\]
By the triangle inequality,
\[	\mathbb{B}_{\rho_\varepsilon}^d(\omega_k,\delta/2)
\subset \mathbb{B}_{\rho_\varepsilon}^d(\omega,3+\delta/2)	\]
for every $k\in \mathcal{I}(\omega)$. On the other hand, the volume comparison
\[	\mu_\varepsilon (\mathbb{B}_{\rho_\varepsilon}^d(\omega,R)) \simeq_d R^d, \quad 0<R\le4,	\]
holds uniformly in $\omega$ and sufficiently small $\varepsilon$. Consequently,
\begin{equation}\label{e:bddoverlap}
\#\mathcal{I}(\omega)(\delta/2)^d
\lesssim_d(3+\delta/2)^d,
\end{equation}
which proves the claimed uniform overlap bound.

Set $G_k=G\mathbf 1_{E_k}$. Since $\operatorname{supp}\beta \subset[1/2,2]$, we have
\begin{equation}\label{e:opsupp}
\operatorname{supp} \mathcal S_{L,\varepsilon}G_k \subset \overline{\mathbb{B}_{\rho_\varepsilon}^d(\omega_k,2+\delta)} \subset \mathbb{B}_{\rho_\varepsilon}^d(\omega_k,3).
\end{equation}
Choose a rotation $R_k$ of $\mathbb S^d$ such that $R_k\omega_k=e_{d+1}$. By rotation invariance of the geodesic distance and surface measure, we may work in the coordinates $\eta=R_k^{-1}\kappa(\varepsilon y)$ and $\omega=R_k^{-1}\kappa(\varepsilon x)$.

The support of $G_k$ is then contained in $|y|<\delta$, while the output is supported in $|x|<3$. Since $d\sigma(\kappa(z))=(1-|z|^2)^{-1/2}\,dz$ and rotations preserve surface measure, we have
\[	d\mu_\varepsilon(\eta)=\frac{dy}{\sqrt{1-\varepsilon^2|y|^2}}, \quad
d\mu_\varepsilon(\omega)=\frac{dx}{\sqrt{1-\varepsilon^2|x|^2}}.	\]
These measures are uniformly comparable to Lebesgue measure on the respective coordinate domains. Define
\[	g_k(y)=\frac{G_k(R_k^{-1}\kappa(\varepsilon y))}{\sqrt{1-\varepsilon^2|y|^2}}	\]
on the transformed support of $G_k$, and set $g_k=0$ elsewhere. Then
\[	\operatorname{supp}g_k \subset \overline{B^d(0,\delta)} \subset B^d(0,10^{-2}).	\]
By rotation invariance,
\[	\rho_\varepsilon \bigl(R_k^{-1}\kappa(\varepsilon x), R_k^{-1}\kappa(\varepsilon y)\bigr) =\phi_\varepsilon(x,y).	\]
Thus, using the change of variables $\eta=R_k^{-1}\kappa(\varepsilon y)$, we obtain
\[	\mathcal S_{L,\varepsilon}G_k (R_k^{-1}\kappa(\varepsilon x))
=\int_{B^d(0,1/\varepsilon)} e^{iL\phi_\varepsilon(x,y)} \beta(\phi_\varepsilon(x,y)) \frac{G_k(R_k^{-1}\kappa(\varepsilon y))} {\sqrt{1-\varepsilon^2|y|^2}}\,dy =T_{L,\varepsilon}g_k(x).	\]
Since the Jacobian factors are uniformly comparable to $1$ on $|x|\le3$ and $|y|\le\delta$, the local estimate \eqref{e:osc-local} gives
\begin{equation}\label{e:local}
\|\mathcal S_{L,\varepsilon}G_k\|_{L^q(d\mu_\varepsilon)}
\lesssim L^{-d/q}\|\beta\|_{C^M([1/2,2])} \|G_k\|_{L^p(d\mu_\varepsilon)},
\end{equation}
with a constant independent of $k$, $L$, and $\varepsilon$.

Since $\mathcal S_{L,\varepsilon}G_k$ is supported in $\mathbb{B}_{\rho_\varepsilon}^d(\omega_k,3)$ and the enlarged balls have uniformly bounded overlap everywhere on the sphere (see \eqref{e:bddoverlap} and \eqref{e:opsupp}), for $1\le q<\infty$ we have
\[	|\mathcal S_{L,\varepsilon}G(\omega) |
\le \#\mathcal{I}(\omega)^{1-1/q} \left(\sum_k |\mathcal S_{L,\varepsilon}G_k(\omega)|^q\right)^{1/q} 	\]
for $\omega\in \mathbb{S}^d$. Thus, the local estimate \eqref{e:local} yields
\[
\begin{aligned}
\|\mathcal S_{L,\varepsilon}G\|_{L^q}
&\lesssim \left(\sum_k \|\mathcal S_{L,\varepsilon}G_k\|_{L^q}^q \right)^{1/q} 
\lesssim L^{-d/q}\|\beta\|_{C^M([1/2,2])} \left(\sum_k\|G_k\|_{L^p}^q \right)^{1/q}\\
&\le L^{-d/q}\|\beta\|_{C^M([1/2,2])} \left(\sum_k\|G_k\|_{L^p}^p
\right)^{1/p} 
= L^{-d/q}\|\beta\|_{C^M([1/2,2])} \|G\|_{L^p}.
\end{aligned}
\]
Here all norms are taken with respect to $d\mu_\varepsilon$, and the last inequality uses $p\le q$. In a similar manner, when $q=\infty$, 
\[
\begin{aligned}
|\mathcal S_{L,\varepsilon}G(\omega)|
&\le \sum_{k\in \mathcal{I}(\omega)} |\mathcal S_{L,\varepsilon}G_k(\omega)|
\lesssim \|\beta\|_{C^M([1/2,2])} \sum_{k\in \mathcal{I}(\omega)} \|G_k\|_{L^p}\\
&\lesssim \|\beta\|_{C^M([1/2,2])} \sup_k\|G_k\|_{L^p}
\lesssim \|\beta\|_{C^M([1/2,2])} \|G\|_{L^p}.
\end{aligned}
\]
This proves \eqref{e:osc-sphere}.

Finally, we transfer this estimate back to the Euclidean coordinates. For $|z|<1/\varepsilon$, set
\[	w_\varepsilon(z) =\sqrt{1-\varepsilon^2|z|^2}.	\]
Given $f\in L^p(\mathbb R^d)$, define $G$ on the upper hemisphere by
\[	G(\kappa(\varepsilon y))=w_\varepsilon(y)f(y), \quad |y|<1/\varepsilon,	\]
and set $G=0$ on the lower hemisphere. Since $d\mu_\varepsilon(\kappa(\varepsilon y))=w_\varepsilon(y)^{-1}\,dy$, we have
\[	T_{L,\varepsilon}f(x) =\mathcal S_{L,\varepsilon}G (\kappa(\varepsilon x))	\]
for $|x|<1/\varepsilon$. Furthermore, since $0<w_\varepsilon\le1$,
\[	\|G\|_{L^p(d\mu_\varepsilon)}\le\|f\|_{L^p(\mathbb R^d)} \]
for every $1\le p\le\infty$. Similarly,
\[	\|T_{L,\varepsilon}f\|_{L^q(B^d(0,1/\varepsilon))}
\le \|\mathcal S_{L,\varepsilon}G\|_{L^q(\mathbb S^d,d\mu_\varepsilon)}	\]
for every $1\le q\le\infty$. Combining these inequalities with \eqref{e:osc-sphere} yields
\[	\|T_{L,\varepsilon}f\|_{L^q(B^d(0,1/\varepsilon))}
\lesssim L^{-d/q}\|\beta\|_{C^M([1/2,2])} \|f\|_{L^p(\mathbb R^d)},	\]
as desired.
\end{proof}

\begin{remark}
The restriction $p\le q$ in Lemma \ref{l:osc} cannot, in general, be removed if the estimate \eqref{e:osc} is to hold uniformly in $\varepsilon$. To see this, choose a nonnegative function $\beta\in C_0^\infty([1/2, \pi/2])$ such that $\beta\ge1$ on $[3/4,3/2]$. Fix $L=1$ and let
\[	f_\varepsilon =\mathbf 1_{B^d(0,(2\varepsilon)^{-1})}. \]
We claim that, for all sufficiently small $\varepsilon>0$,
\[	|T_{1,\varepsilon}f_\varepsilon(x)|\gtrsim 1	\]
whenever $|x|<(4\varepsilon)^{-1}$.

Indeed, if $|x|<(4\varepsilon)^{-1}$ and $|y|<(2\varepsilon)^{-1}$,
the curve-length argument gives 
\[	|x-y|\le\phi_\varepsilon(x,y)\le{2}|x-y|/\sqrt{3},	\]
for sufficiently small $\varepsilon$. For each such $x$, define 
\[	A_x=\{y\in \mathbb R^d\colon 3/4\le|x-y|\le 3\sqrt{3}/4\}.	\]
For sufficiently small $\varepsilon$, we have $A_x\subset B^d(0,(2\varepsilon)^{-1})$. Moreover, if $y\in A_x$, then
\[	3/4\le\phi_\varepsilon(x,y)\le 3/2.	\]
Since $\beta$ is nonnegative and supported in $[1/2,\pi/2]$, we have 
\[	\cos(\phi_\varepsilon(x,y)) \beta(\phi_\varepsilon(x,y))\ge0	\]
for all $x,y$ in the domain. Consequently,
\[	|T_{1,\varepsilon}f_\varepsilon(x)| 
\ge \int_{B^d(0,(2\varepsilon)^{-1})} \cos(\phi_\varepsilon(x,y))\beta(\phi_\varepsilon(x,y))\,dy \ge \cos(3/2) \int_{A_x} dy \gtrsim 1.	\]
It follows that
\[	\frac{\|T_{1,\varepsilon}f_\varepsilon\|_{L^q}}{\|f_\varepsilon\|_{L^p}} \gtrsim\varepsilon^{-d(1/q-1/p)}.	\]
If $p>q$, the right-hand side tends to infinity as $\varepsilon\to0$. Thus, the estimate \eqref{e:osc} cannot hold uniformly in $\varepsilon$ when $p>q$.
\end{remark}

\begin{remark}
In the proof of \cite[Theorem 1.2]{MR3888581}, Proposition 2.4 was used to derive the dyadic estimate (3.14) therein. However, Proposition 2.4 concerns fixed compactly supported amplitudes, whereas the spatial supports of the amplitudes arising from dyadic rescaling expand as the scale tends to zero. Consequently, the uniformity of the estimate with respect to the dyadic parameter was not fully justified in the original argument. Lemma \ref{l:osc} supplies the uniform estimate required in that argument.
\end{remark}

\subsection{Auxiliary lemmas}
We first recall the following standard estimates for the derivatives of Bessel functions of the first kind near the origin (see, e.g., \cite{MR1349110}). These estimates will be useful in analyzing the behavior of the kernels arising from spherical harmonic projections.

\begin{lemma}\label{l_Jder}
For every integer $d\ge2$, we have
\[	|J_{\frac{d-2}{2}}'(t)| \lesssim_d
\begin{cases}
t^{\frac{d-4}{2}}, & d\ge3,\\
t, & d=2,
\end{cases}	\]
for $0<t\le1$.
\end{lemma}

We also recall Bourgain's summation trick, which combines estimates with opposing dyadic growth rates to obtain Lorentz-space bounds. Originating in Bourgain's work \cite{MR812567}, the argument was further developed by Bak \cite{Bak97}, who obtained stronger conclusions when certain exponents coincide. An abstract formulation in interpolation spaces was subsequently given by Carbery, Seeger, Wainger, and Wright \cite{CSWW99}.
\begin{lemma}\label{l:bourgain} 
Let $\epsilon_0,\epsilon_1>0$ and $1\le p_0,p_1,q_0,q_1\le\infty$. For each $j\in\mathbb Z$, let $T_j$ be a linear operator satisfying
\[	\|T_jf\|_{L^{q_0}} \le M_0 2^{\epsilon_0 j}\|f\|_{L^{p_0}}	\quad\text{and}\quad
\|T_jf\|_{L^{q_1}} \le M_1 2^{-\epsilon_1 j}\|f\|_{L^{p_1}}.	\]
Set
\[	\theta=\frac{\epsilon_1}{\epsilon_0+\epsilon_1},\quad \frac1p=\frac{\theta}{p_0}+\frac{1-\theta}{p_1}, \quad \frac1q=\frac{\theta}{q_0}+\frac{1-\theta}{q_1}.	\]
Then
\[	\bigg\|\sum_{j\in\mathbb Z}T_jf \bigg\|_{L^{q,\infty}} \le C M_0^\theta M_1^{1-\theta} \|f\|_{L^{p,1}}.	\]
Moreover, if $q_0=q_1=q$, then
\[	\bigg\|\sum_{j\in\mathbb Z}T_jf \bigg\|_{L^q} \le C M_0^\theta M_1^{1-\theta} \|f\|_{L^{p,1}}.	\]
Here, $C$ depends only on $\epsilon_0$, $\epsilon_1$, $p_0$, $p_1$, $q_0$, $q_1$. When
$p=\infty$, the norm $\|f\|_{L^{p,1}}$
on the right-hand side is replaced by
$\|f\|_{L^\infty}$. As usual, $L^{\infty,\infty}=L^\infty$.
\end{lemma}

\section{Proof of the upper bounds} \label{sec:diff}
In this section, we prove the estimates \eqref{e:diff}, \eqref{e:diff3}, \eqref{e:rwk}, and \eqref{e:wk} in Theorem \ref{t:diff}. For every $(1/p, 1/q)\in \mathfrak{R}$, the triangle inequality gives
\[	\|\Pi_{n+\lambda}^d- \Pi_n^d \|_{p\to q} \le \|\Pi_{n+\lambda}^d\|_{p\to q} + \|\Pi_n^d\|_{p\to q}.	\]
If $(1/p,1/q)$ lies outside $[A_1^d, B_1^d, B_1^{d\prime}, A_1^{d\prime}, E]$, then $\alpha_1^d(p,q)=\alpha_2^d(p,q)$. Hence, the estimates \eqref{e:diff} follow immediately from \eqref{e:spec} and the triangle inequality for all 
\[	(1/p,1/q)\in \bigl( \tilde{\mathcal{Q}}_2^d\cup \tilde{\mathcal{R}}_2^d \cup \tilde{\mathcal{R}}_2^{d\prime} \bigr) \setminus [ A_1^d, B_1^d, B_1^{d\prime}, A_1^{d\prime}, E ].	\] 
It therefore suffices to consider the remaining admissible points in $[A_1^d,B_1^d,B_1^{d\prime},A_1^{d\prime},E]$.

As in \cite[Section 3]{MR3888581}, we first reduce the desired estimates to a sufficiently small geodesic ball $\mathcal B_r^d$ centered at the north pole $e_{d+1}=(0,\ldots,0,1)$, where
\[	\mathcal B_r^d 
:=\mathbb{B}_{\rho_1}^d(e_{d+1},r)
=\bigl\{\zeta\in\mathbb S^d\colon \arccos(e_{d+1}\cdot\zeta)<r\bigr\}.	\]
Indeed, the zonal kernel representation \eqref{e:zon_conv} shows that $\Pi_{n+\lambda}^d-\Pi_n^d$ commutes with rotations. Since $\mathbb S^d$ is compact, it can be covered by finitely many rotations of $\mathcal B_r^d$. As rotations preserve surface measure and hence the Lebesgue and Lorentz norms, the corresponding global estimates follow from the local estimates.
 
In view of the preceding reductions, it suffices to establish the estimates in the following proposition. We explain below how these estimates imply all the upper bounds in Theorem \ref{t:diff}.
\begin{prop}\label{l:ets} 
Let $d\ge2$, and let $\lambda$ be a fixed positive even integer. For sufficiently small fixed $r>0$, the following estimates hold for all positive integers $n$, with implicit constants independent of $n$.
\begin{itemize}
\item If $d\ge 4$, then 
\[	\|(\Pi_{n+\lambda}^d-\Pi_n^d)f\|_{L^\infty (\mathcal B_r^d)} \lesssim n^{d-2}\|f\|_{L^1(\mathbb{S}^d)}.	\]
Moreover, the restricted weak-type estimate
\[	\|(\Pi_{n+\lambda}^d-\Pi_n^d)f\|_{L^{q,\infty}(\mathcal B_r^d)} \lesssim n^{\frac{d-1}2 -\frac dq} \|f\|_{L^{p,1}(\mathbb{S}^d)}	\]
holds for $(1/p,1/q)=B_2^d$, and 
\[	\|(\Pi_{n+\lambda}^d-\Pi_n^d)f\|_{L^q(\mathcal B_r^d)} 
	\lesssim n^{\frac{d-1}2 -\frac dq} \|f\|_{L^{p,1}(\mathbb{S}^d)}	\]
whenever $(1/p,1/q) \in [A_2^d, B_2^d)$. 
\item If $d=3$, then
\[\|(\Pi_{n+\lambda}^3-\Pi_n^3)f \|_{L^q(\mathcal B_r^3)} \lesssim n^{1-\frac3q}\|f\|_{L^p(\mathbb{S}^3)}\]
for $(1/p,1/q) \in [A_1^3, B_1^3, E]$.
\item If $d=2$, then
\[\|(\Pi_{n+\lambda}^2-\Pi_n^2)f\|_{L^\infty(\mathcal B_r^2)} \lesssim n^{1/2} \|f\|_{L^1(\mathbb{S}^2)}.\] 
\end{itemize}
\end{prop} 

We first explain how Proposition \ref{l:ets} implies the upper bounds in Theorem \ref{t:diff}. By the localization argument above, all the estimates in Proposition \ref{l:ets} extend to the whole sphere. 

We shall use real interpolation of Lorentz-space estimates to obtain strong-type estimates at intermediate points. When both the domain and target exponents vary, the strong-type estimate follows from real interpolation and the embedding $L^{q,p}\hookrightarrow L^q$ for $p\le q$. When the target space is fixed as $L^\infty$, we interpolate only the domain spaces. Note that the power of $n$ in \eqref{e:diff} is affine in $(1/p,1/q)$ on each of the four regions, and the endpoint estimates agree with the corresponding affine functions on their boundaries.

Choose a point $Q=(a,b)$ on the open line segment $(\tilde{C}^d,B_1^d)$ and set $P=(a,0)$. Since both $P$ and $Q$ belong to $\tilde{\mathcal R}_1^d$, the desired strong-type estimates at these points follow from \eqref{e:spec} and the triangle inequality.

Suppose first that $d\ge4$. By self-adjointness and duality, the estimates in Proposition \ref{l:ets} at $B_2^d$ and on $[A_2^d,B_2^d)$ yield the restricted weak-type estimate at $B_2^{d\prime}$ and the weak-type estimates on $[A_2^{d\prime},B_2^{d\prime})$, respectively. This establishes \eqref{e:rwk} and \eqref{e:wk}.

Interpolating the restricted weak-type estimates at $B_2^d$ and $B_2^{d\prime}$, we obtain strong-type estimates on $(B_2^d,B_2^{d\prime})$. Interpolating the strong-type estimate at $E$ with the estimates on $[A_2^d,B_2^d]$ gives the desired strong-type estimates on
\[	[E,A_2^d,B_2^d]\setminus[A_2^d,B_2^d].	\]
Together with the dual estimates and those obtained by interpolation between $E$ and the points of $(B_2^d,B_2^{d\prime})$, these cover the entire region $\mathcal P_2^d$.

Next, interpolating between $P$ and $A_2^d$, and between $Q$ and $B_2^d$, we obtain strong-type estimates on $[P,A_2^d)$ and $[Q,B_2^d)$, respectively. Interpolating between these two line segments gives the desired estimates in the portion of $\tilde{\mathcal R}_2^d$ not already covered by \eqref{e:spec}. The estimates in $\tilde{\mathcal R}_2^{d\prime}$ then follow by duality. Similarly, interpolating the strong-type estimates on $[Q,B_2^d)$ with their duals gives the remaining estimates in $\tilde{\mathcal Q}_2^d$.

When $d=2$ or $d=3$, the argument is simpler. In both cases, the strong-type estimate at $E$ given by Proposition \ref{l:ets}, together with the estimates at $P$, $Q$, and their dual points, yields by interpolation the desired estimates on the triangles $[P,Q,E]$, $[P',Q',E]$, and $[Q,Q',E]$. These triangles cover all the remaining points in the asserted range.

Thus, in every dimension $d\ge2$, the upper bounds in Theorem \ref{t:diff} follow from Proposition \ref{l:ets}. We now turn to the proof of the proposition.

Throughout the proof of Proposition \ref{l:ets}, we fix 
\begin{equation}\label{r_first}
	r= 10^{-2} \min\{1, \varepsilon_0\},
\end{equation}
where $\varepsilon_0$ is the positive constant given in Lemma \ref{l:osc}. Without loss of generality, we may assume that 
\begin{equation}\label{e_ln}
	n\ge \max\{d, \lambda, (4r)^{-1}\}.
\end{equation}
By a smooth partition of unity, it suffices to consider functions $f$ supported in one of the following three regions:
\begin{align*}
 \mathbb{S}^d_+ &\coloneqq\{\xi \in \mathbb{S}^d \colon 1-100r^2 \le \xi\cdot e_{d+1} \le 1\}, \\
 \mathbb{S}^d_- &\coloneqq\{\xi \in \mathbb{S}^d \colon -1\le \xi \cdot e_{d+1} \le -1+100r^2 \},  \\
 \mathbb{S}^d_0 &\coloneqq\{\xi \in \mathbb{S}^d \colon -1+50r^2\le \xi\cdot e_{d+1} \le 1-50r^2\}. 
\end{align*}
Since $\lambda$ is even, the symmetry \eqref{e_sym} implies that the case $\operatorname{supp} f\subset\mathbb S_-^d$ reduces to the case $\operatorname{supp} f\subset\mathbb S_+^d$ under the antipodal map $\xi\mapsto-\xi$. Thus, it suffices to consider $\operatorname{supp} f\subset\mathbb S_+^d$ and $\operatorname{supp} f\subset\mathbb S_0^d$.

The following lemma ensures that the angular distance 
\[	\theta_{\xi,\zeta}=\arccos(\xi\cdot\zeta)	\] 
remains uniformly bounded away from $\pi$ for $\zeta\in\mathcal B_r^d$ and $\xi\in\mathbb S_+^d\cup\mathbb S_0^d$, allowing us to apply the asymptotic expansion \eqref{e:asymp} uniformly.

\begin{lemma}\label{l:th}
Let $\zeta \in \mathcal{B}_r^d$. If $\xi \in \mathbb{S}^d_0$, then $5r < \theta_{\xi, \zeta} < \pi-5r$, whereas if $\xi\in \mathbb{S}^d_+$, then $0\le \theta_{\xi, \zeta} < 25r$.
\end{lemma}
\begin{proof} 
For $\xi \in \mathbb{S}^d_0$, we have $-1+50r^2\le \cos \theta_{\xi, e_{d+1}} \le 1-50r^2$. Let $0<\theta_0<1$ be the unique solution to $\cos\theta_0 = 1-50r^2$. Then it follows that $\theta_0\le \theta_{\xi, e_{d+1}}\le \pi-\theta_0$. Moreover, since $\cos\theta_0>1-\theta_0^2/2$, we obtain $10r<\theta_0$, and hence $10r<\theta_{\xi,e_{d+1}}<\pi-10r$. On the other hand, since $\zeta \in \mathcal B_r^d$, we have $0\le \theta_{\zeta, e_{d+1}}<r$. By the geodesic triangle inequality on the unit sphere, it follows that $\theta_{\xi, \zeta} \le \theta_{\zeta, e_{d+1}} +\theta_{\xi, e_{d+1}} <\pi-9r$ and $\theta_{\xi, \zeta} \ge \theta_{\xi, e_{d+1}} -\theta_{\zeta, e_{d+1}}>9r$. 

For $\xi\in \mathbb{S}^d_+$, we have $0\le \theta_{\xi,e_{d+1}} \le \arccos(1-100r^2)=:\varphi$. Since $0<\varphi<1$ and $\cos\varphi<1-\varphi^2/4$, it follows that $1-100r^2<1-\varphi^2/4$, which yields $\varphi<20r$. Consequently, the geodesic triangle inequality gives $\theta_{\xi,\zeta} \le\theta_{\xi,e_{d+1}} +\theta_{\zeta,e_{d+1}} <20r+r=21r$. In particular, the inequalities in the lemma follow.
\end{proof}

First, suppose that $\operatorname{supp} f\subset\mathbb S_0^d$. The argument in \cite[Section 3.1]{MR3888581}, together with Lemma \ref{l:th}, yields
\[	\|\Pi_n^d f\|_{L^q(\mathcal B_r^d)} \lesssim n^{\frac{d-1}{2}-\frac dq} \|f\|_{L^p(\mathbb S^d)}	\]
whenever $(1/p,1/q)\in\mathfrak R$ satisfies \eqref{e:bi-lin}. Since $\lambda$ is fixed, the triangle inequality gives
\[	\|(\Pi_{n+\lambda}^d-\Pi_n^d)f\|_{L^q(\mathcal B_r^d)}\lesssim n^{\frac{d-1}{2}-\frac dq}\|f\|_{L^p(\mathbb S^d)}	\]
for the same range of exponents. These bounds imply all the required estimates in Proposition \ref{l:ets} when $\operatorname{supp} f\subset\mathbb S_0^d$.

For the remainder of this section, we assume that 
\[\operatorname{supp} f\subset\mathbb S_+^d.\] 
To simplify notation, we set
\begin{equation}\label{def_hcl}
h(\theta) = \frac{2 \Gamma(d/2)}{\sigma (\mathbb{S}^d)\Gamma (d)} \left( \sin \frac{\theta}{2} \cos \frac{\theta}{2} \right)^{-\frac{d-2}{2}} \left( \frac {\theta}{\sin\theta} \right)^\frac{1}{2}, \quad c_l(n) = \frac{N\Gamma(n+d -1)}{\Gamma(n+1)} N^{-\frac {d-2}{2}-l},
\end{equation}
and rewrite \eqref{e:asymp} as
\begin{equation}\label{e:Z_asym}
\mathbf{Z}_n^d(\cos\theta) 
=h(\theta)\left[\sum_{l=0}^{m-1} A_l(\theta)c_l(n) J_{\frac{d-2}{2}+l}(N\theta)+\theta^{\frac{d-2}{2}} c_0(n)N^{\frac{d-2}{2}}
R_{n,m}(\theta) \right],
\end{equation}
where $R_{n,m}(\theta)=O(N^{-m})$ uniformly for $0\le\theta\le25r$. For $0<\theta\le25r$, we have
\begin{equation}\label{e:common}
h(\theta)\simeq (\sin\theta)^{-\frac{d-1}{2}}\theta^{\frac12} \simeq\theta^{-\frac{d-2}{2}},
\quad c_l(n)\simeq N^{\frac d2-l},
\end{equation}
with implicit constants depending only on $d$. Although $h(\theta)$ is singular at $\theta=0$ when $d>2$, the products $h(\theta)J_{\frac{d-2}{2}+l}(N\theta)$, $0\le l\le m-1$, and the factor $h(\theta)\theta^{\frac{d-2}{2}}$ all extend continuously to $\theta=0$. All such expressions are understood in this sense.

We next decompose the kernel of $\Pi_{n+\lambda}^d-\Pi_n^d$ by separating the leading Bessel contribution from the higher-order terms in the asymptotic expansion \eqref{e:Z_asym}. Recall that the coefficients $A_l$ are independent of $n$ and that $A_0(\theta)=1$. We write
\[	\mathbf{Z}_{n+\lambda}^d(\cos\theta)-\mathbf{Z}_n^d(\cos\theta) =\sum_{j=1}^4 K_{j,n}^d(\theta) +\mathcal E_n^d(\theta),	\]
where
\begin{align*}
K_{1,n}^d(\theta)
	&\coloneqq h(\theta)c_0(n+\lambda) \left[ J_{\frac{d-2}{2}}((N+\lambda)\theta) -J_{\frac{d-2}{2}}(N\theta) \right],\\
K_{2,n}^d(\theta)
	&\coloneqq h(\theta) \left[c_0(n+\lambda)-c_0(n)\right] J_{\frac{d-2}{2}}(N\theta),\\
K_{3,n}^d(\theta)
	&\coloneqq h(\theta) \sum_{l=1}^{m-1} A_l(\theta)c_l(n+\lambda) J_{\frac{d-2}{2}+l}((N+\lambda)\theta),\\
K_{4,n}^d(\theta)
	&\coloneqq -h(\theta) \sum_{l=1}^{m-1}
A_l(\theta)c_l(n) J_{\frac{d-2}{2}+l}(N\theta),\\
\mathcal E_n^d(\theta)
	&\coloneqq h(\theta)\theta^{\frac{d-2}{2}} \bigg[ c_0(n+\lambda)(N+\lambda)^{\frac{d-2}{2}} R_{n+\lambda,m}(\theta)-c_0(n)N^{\frac{d-2}{2}} R_{n,m}(\theta) \bigg].
\end{align*}
The first term captures the cancellation between the leading Bessel factors, whereas the remaining terms arise from the difference of the leading coefficients and the higher-order terms in the asymptotic expansion.

Since $h(\theta)\theta^{\frac{d-2}{2}} \simeq1$, it follows from \eqref{e:common} that
\[	|\mathcal E_n^d(\theta)|
\lesssim h(\theta)\theta^{\frac{d-2}{2}} \left( (N+\lambda)^{d-1-m} +N^{d-1-m} \right)
\lesssim N^{d-1-m}	\]
uniformly for $\theta=\theta_{\xi,\zeta}$ with $\zeta\in\mathcal B_r^d$ and $\xi\in\mathbb S_+^d$. We henceforth fix $m=d-1$, so that $|\mathcal E_n^d(\theta)|\lesssim1$. When $d=2$, the sums defining $K_{3,n}^d$ and $K_{4,n}^d$ are empty, and hence $K_{3,n}^2=K_{4,n}^2=0$. The uniform bound on $\mathcal E_n^d$ immediately yields
\[	\left\| \int_{\mathbb S^d} \mathcal E_n^d(\theta_{\xi,\zeta}) f(\xi)\,d\sigma(\xi) \right\|_{L_\zeta^\infty(\mathcal B_r^d)}
\lesssim \|f\|_{L^1(\mathbb S^d)}.	\]
Since $\mathbb S^d$ and $\mathcal B_r^d$ have finite measure, it follows that
\[	\left\| \int_{\mathbb S^d} \mathcal E_n^d(\theta_{\xi,\zeta}) f(\xi)\,d\sigma(\xi) \right\|_{L_\zeta^q(\mathcal B_r^d)} \lesssim \|f\|_{L^p(\mathbb S^d)}	\]
for all $1\le p,q\le\infty$. Together with the standard embeddings between Lebesgue and Lorentz spaces, these bounds imply the corresponding estimates in Proposition \ref{l:ets}. Thus, it remains to estimate the operators associated with $K_{j,n}^d$, $1\le j\le4$.

For $j\in\{1,2,3,4\}$ and $f$ supported in $\mathbb S_+^d$, define
\[	T_{j,n}^d f(\zeta)= \int_{\mathbb S^d} K_{j,n}^d(\theta_{\xi,\zeta}) f(\xi)\,d\sigma(\xi), \quad \zeta\in\mathcal B_r^d.	\]
To complete the proof of Proposition \ref{l:ets}, it suffices to establish the following estimates.
\begin{prop}\label{p:ets} 
Let $j\in\{1,2,3,4\}$, and suppose that $\operatorname{supp} f\subset\mathbb S_+^d$. Then the following estimates hold, with implicit constants independent of $n$.
\begin{itemize}
\item If $d\ge 4$, then 
\begin{equation}\label{e:goal1}
	\|T_{j,n}^d f \|_{L^\infty(\mathcal B_r^d)} \lesssim n^{d-2} \|f\|_{L^1(\mathbb{S}^d)} 
\end{equation}
and
\begin{equation}\label{e:goal-rest1} 
\|T_{j,n}^d f \|_{L^{\frac{2d(d+1)}{(d-1)(d-3)},\infty}(\mathcal B_r^d)} 
	\lesssim n^{\frac{2(d-1)}{d+1}} \|f\|_{L^{\frac{2d}{d+3},1}(\mathbb{S}^d)}.
\end{equation}
Furthermore, we have 
\begin{equation} \label{e:goal-wk1}
\|T_{j,n}^d f \|_{L^{q}(\mathcal B_r^d)} \lesssim n^{\frac{d-1}2 -\frac dq} \|f\|_{L^{\frac{2d}{d+3},1}(\mathbb{S}^d)} 
\end{equation}
for $\frac{2d(d+1)}{(d-1)(d-3)}<q\le \infty$. 
\item If $d=3$, then 
\begin{equation}\label{e:3d1inf}
\|T_{j,n}^3 f \|_{L^q(\mathcal B_r^3)} 
	\lesssim n^{1-\frac3q} \|f\|_{L^p(\mathbb{S}^3)}
\end{equation}
for $(1/p,1/q)\in [A_1^3, B_1^3, E]$. 
\item If $d=2$, then 
\begin{equation}\label{e:2d1inf}
\|T_{j,n}^2 f \|_{L^\infty(\mathcal B_r^2)} \lesssim n^{1/2} \|f\|_{L^1(\mathbb{S}^2)}.
\end{equation}
\end{itemize}
\end{prop}

\subsection{Proof of Proposition \ref{p:ets}}
Recall from Lemma \ref{l:th} that $0\le\theta_{\xi,\zeta}<25r$ for all $\zeta\in\mathcal B_r^d$ and $\xi\in\mathbb S_+^d$. For each $n$ satisfying \eqref{e_ln}, we split the integral into two parts according to the angular distance $\theta=\theta_{\xi,\zeta}$:
\[	0\le\theta\le(2N)^{-1} \quad\text{and}\quad (2N)^{-1}<\theta<25r.	\]

\subsubsection{The case $0\le \theta\le (2N)^{-1}$} 
In this regime, we obtain the following.
\begin{prop}\label{p_ptker}
Under the assumptions of Proposition \ref{p:ets}, we have
\[	|K_{j,n}^d(\theta)|\lesssim N^{d-2}	\]
uniformly for $0\le \theta\le (2N)^{-1}$. Consequently, 
\begin{equation}\label{e_pole}
	\left\| \int_{\theta_{\xi, \zeta} \le \frac{1}{2N}} K_{j,n}^d (\theta_{\xi, \zeta}) f(\xi) \, d\sigma(\xi)\right\|_{L_\zeta^q(\mathcal B_r^d)} 
	\lesssim n^{d(\frac{1}{p}-\frac{1}{q})-2} \|f\|_{L^p(\mathbb{S}^d)}
\end{equation}
for all $1\le p\le q\le \infty$. 
\end{prop}
The estimates in \eqref{e_pole}, together with the standard embeddings between Lebesgue and Lorentz spaces, imply all the corresponding bounds required in Proposition \ref{p:ets}. 
\begin{proof}[Proof of Proposition \ref{p_ptker}] 
We first consider $K_{1,n}^d$ for $0<\theta\le(2N)^{-1}$. By the mean value theorem, there exists $t_\ast \in (N\theta, (N+\lambda)\theta)$ such that 
\[	 J_{\frac{d-2}2} ((N+\lambda)\theta) -  J_{\frac{d-2}2} (N\theta) = J_\frac{d-2}{2}'(t_\ast) \lambda \theta.	\]
Since $N=n+\frac{d-1}{2}>\lambda$, we have 
\[	N\theta<t_\ast<2N\theta\le1.	\] 
By Lemma \ref{l_Jder}, 
\[	 \left| J_{\frac{d-2}2}((N+\lambda)\theta)- J_{\frac{d-2}2}(N\theta) \right| \lesssim_d 
\begin{cases} 
(N\theta)^{\frac{d-4}2} \lambda\theta &\text{if} \ \ d\ge 3, \\
(N\theta) \lambda\theta &\text{if} \ \ d=2.
\end{cases}
 	\]
It follows from \eqref{e:common} that 
\begin{equation} \label{e:K1n}
	|K_{1,n}^d(\theta)| \lesssim_{d, \lambda}  N^{d-2}.
\end{equation} 

We next consider $K_{2,n}^d$.	Since $d\ge2$ is an integer, we have
\[	\frac{\Gamma(t+d-1)}{\Gamma(t+1)} =\prod_{k=1}^{d-2}(t+k).	\]
Extending $c_0$ to a function of a real variable $t>0$ by the same expression as in \eqref{def_hcl}, we obtain
\[	c_0(t) =\left(t+\frac{d-1}{2}\right)^{2-\frac d2} \prod_{k=1}^{d-2}(t+k).	\]
Differentiating, we find that
\[	c_0'(t) =c_0(t)\left[ \sum_{k=1}^{d-2}\frac1{t+k} +\frac{2-\frac d2}{t+\frac{d-1}{2}} \right].	\]
For $t\ge d$, we have $c_0(t)\simeq t^{d/2}$, and hence
\[	|c_0'(t)|\lesssim_d t^{\frac d2-1}.	\]
By the mean value theorem,
\begin{equation}\label{e:c0diff}
|c_0(n+\lambda)-c_0(n)|
\le\lambda\sup_{n<t<n+\lambda}|c_0'(t)|
\lesssim_{d,\lambda}n^{\frac d2-1}.
\end{equation}
Combining \eqref{e:c0diff}, \eqref{e:common}, and the standard bound $|J_{\frac{d-2}{2}}(t)| \lesssim_d t^{\frac{d-2}{2}}$ for $0<t\le 1$, we obtain
\begin{equation}\label{e:K2n_upp}
|K_{2,n}^d(\theta)| \lesssim_{d,\lambda} \theta^{-\frac{d-2}{2}} N^{\frac d2-1} (N\theta)^{\frac{d-2}{2}} =N^{d-2}.
\end{equation}

Finally, we consider $K_{3,n}^d$ and $K_{4,n}^d$ together, as they can be handled by similar arguments. Since each $A_l$ is independent of $n$ and is bounded on $[0,25r]$, it follows from \eqref{e:common} and the small-argument bounds for Bessel functions that
\[	|K_{j,n}^d(\theta)| \lesssim_{d,\lambda} \theta^{-\frac{d-2}{2}} \sum_{l=1}^{d-2} N^{\frac d2-l}(N\theta)^{\frac{d-2}{2}+l} \lesssim_{d,\lambda}N^{d-2}	\]
for $0<\theta\le(2N)^{-1}$ and $j=3,4$.

The preceding kernel bounds give, for each $j$,
\begin{equation}\label{e_ker}
	\left\| \int_{\theta \le (2N)^{-1}} K_{j,n}^d (\theta) f(\xi) \, d\sigma(\xi)\right\|_{L^q(\mathcal B_r^d)} \lesssim N^{d-2} \left\| \int_{\theta \le (2N)^{-1}} |f(\xi)| d\sigma(\xi)\right\|_{L^q(\mathcal B_r^d)}.
\end{equation}
Since
\[	|\xi-\zeta|=\sqrt{2(1-\xi\cdot\zeta)} =2\sin\frac{\theta_{\xi,\zeta}}2	\]
and $\theta_{\xi,\zeta}<25r<1$, we have
\begin{equation}\label{e:theta}
\theta_{\xi,\zeta}\simeq|\xi-\zeta|.
\end{equation}
As seen in the proof of Lemma \ref{l:th}, $\xi\in\mathbb S_+^d$ implies $\theta_{\xi,e_{d+1}}<20r$. Using the parametrization \eqref{e:para}, we may write $\xi=\kappa(y)$ and $\zeta=\kappa(x)$, where $|y|\le20r$ and $|x|<r$. Since $|\nabla\sqrt{1-|z|^2}|=\frac{|z|}{\sqrt{1-|z|^2}} \lesssim r$ for $|z|\le20r$, the mean value theorem gives
\[	\bigl|\sqrt{1-|x|^2}-\sqrt{1-|y|^2}\bigr| \lesssim r|x-y|.	\]
Consequently, 
\begin{equation}\label{e_dist}
|\xi-\zeta|^2 =|x-y|^2+\bigl(\sqrt{1-|x|^2} -\sqrt{1-|y|^2}\bigr)^2 \simeq |x-y|^2.
\end{equation}
Moreover, the surface measure satisfies
\[	d\sigma(\xi)=(1-|y|^2)^{-1/2}\,dy \simeq dy,	\]
and similarly for $\zeta$. Consequently, by \eqref{e:theta}, \eqref{e_dist}, and Young's inequality for convolutions,
\[	\left\| \int_{\theta_{\xi,\zeta}\le(2N)^{-1}} |f(\xi)|\,d\sigma(\xi) \right\|_{L^q_\zeta(\mathcal B_r^d)}
\lesssim N^{-d(1+\frac1q-\frac1p)} \|f\|_{L^p(\mathbb S^d)}	\]
for all $1\le p\le q\le\infty$. Combining this with \eqref{e_ker} proves \eqref{e_pole}.
\end{proof}

\subsubsection{The case $(2N)^{-1}<\theta<25r$}
We use the large-argument Hankel expansions, which yield, for every positive integer $M$,
\begin{equation}\label{e:bessel}
J_\nu(t) =\sum_\pm e^{\pm it} \left[ \sum_{m=0}^{M-1} a_{\nu,m}^\pm t^{-m-\frac12} +r_{\nu,M}^\pm(t) \right], \quad t\gtrsim1,
\end{equation}
where $r_{\nu,M}^\pm\in S^{-M-\frac12}([\delta,\infty))$ for every $\delta>0$ (see, e.g., \cite[Sections 7.2 and 7.33]{MR1349110}). In particular, the remainder
\[	R_{\nu,M}(t) \coloneqq \sum_\pm e^{\pm it}r_{\nu,M}^\pm(t)	\]
satisfies
\[	|R_{\nu,M}'(t)| \lesssim_{\nu,M,\delta} t^{-M-\frac12}, \quad t\ge\delta.	\]

We first consider the operator associated with the kernel $K_{1,n}^d$. Fix an integer $M=M(d)>(d+3)/2$. For notational convenience, set $R_M\coloneqq R_{\frac{d-2}{2},M}$. Applying \eqref{e:bessel}, we obtain
\begin{equation}\label{e:besseldiff}
\begin{aligned}
&J_{\frac{d-2}{2}}((N+\lambda)\theta) -J_{\frac{d-2}{2}}(N\theta)\\
&= \sum_\pm\sum_{m=0}^{M-1} a_{\frac{d-2}{2},m}^\pm \bigl[ e^{\pm i(N+\lambda)\theta} ((N+\lambda)\theta)^{-m-\frac12} -e^{\pm iN\theta}(N\theta)^{-m-\frac12} \bigr]\\
&\quad +R_M((N+\lambda)\theta)-R_M(N\theta).
\end{aligned}
\end{equation}
By the fundamental theorem of calculus and the bound on $R_M'$, we obtain
\[	|R_M((N+\lambda)\theta)-R_M(N\theta)| \lesssim_{d,\lambda} (N\theta)^{-M-\frac12}\theta.	\]
By \eqref{e:common}, the contribution of the remainder terms in \eqref{e:besseldiff} to $\|T_{1,n}^df\|_{L^q(\mathcal B_r^d)}$ is bounded by
\begin{align}
&\left\| \int_{(2N)^{-1}<\theta<25r} h(\theta)c_0(n+\lambda) \big[ R_M((N+\lambda)\theta)-R_M(N\theta) \big]f(\xi)\,d\sigma(\xi) \right\|_{L^q(\mathcal B_r^d)} \nonumber\\
&\lesssim N^{\frac{d-1}{2}-M} \left\| \int_{(2N)^{-1}<\theta<25r} \theta^{-\frac{d-3}{2}-M} |f(\xi)|\,d\sigma(\xi) \right\|_{L^q(\mathcal B_r^d)}. \label{r-t1}
\end{align}
Using the parametrization \eqref{e:para}, the estimates \eqref{e:theta} and \eqref{e_dist}, and Young's inequality, the right-hand side of \eqref{r-t1} is bounded by
\begin{align*}
&N^{\frac{d-1}{2}-M} \left\| |x|^{-\frac{d-3}{2}-M} \right\|_{L^s(1/N\lesssim|x|\lesssim1)} \|f\|_{L^p(\mathbb S^d)}\\
&\lesssim N^{\frac{d-1}{2}-M} N^{\frac{d-3}{2}+M-\frac ds} \|f\|_{L^p(\mathbb S^d)}\\
&= N^{d(\frac1p-\frac1q)-2} \|f\|_{L^p(\mathbb S^d)},
\end{align*}
where $s^{-1}=1-p^{-1}+q^{-1}$ and $1\le p\le q\le\infty$.

As in the small-angle case, this bound is sufficient for all the corresponding estimates in Proposition \ref{p:ets}. It remains to treat the finite sums in \eqref{e:besseldiff}. We first consider the leading terms corresponding to $m=0$.

Since the two choices of sign are treated identically, we focus on the kernel
\begin{equation}\label{e:ker1}
\mathcal K_{1,n}^d(\theta) =\chi(\theta)h(\theta)c_0(n+\lambda) \left[ e^{i(N+\lambda)\theta} ((N+\lambda)\theta)^{-\frac12} -e^{iN\theta}(N\theta)^{-\frac12} \right],
\end{equation}
where $\chi\in C_0^\infty([(4N)^{-1},40r])$ is a cutoff function satisfying $\chi(\theta)=1$ for $(2N)^{-1}\le\theta\le25r$ and
\[	|\chi^{(k)}(\theta)|\lesssim_k\theta^{-k}	\]
for every nonnegative integer $k$, uniformly in $n$. The additional contribution from the interval $(4N)^{-1}\lesssim\theta \lesssim(2N)^{-1}$ is controlled by Young's inequality, as in \eqref{e_pole}.

We decompose the kernel as 
\begin{equation}\label{e:ker1-decomp}
	\mathcal{K}_{1,n}^d (\theta) 
	= c_0(n+\lambda)(N+\lambda)^{-\frac12} e^{iN\theta} a(\theta) + c_0(n+\lambda) \left( (N+\lambda)^{-\frac12} - N^{-\frac12} \right) e^{iN\theta} b(\theta),
\end{equation}
where 
\begin{equation}\label{e_symb}	
a(\theta)\coloneqq\chi(\theta) h(\theta) (e^{i\lambda\theta}-1) \theta^{-\frac12} ,\quad  b(\theta)\coloneqq\chi(\theta) h(\theta) \theta^{-\frac12}.
\end{equation} 
Straightforward differentiation yields the symbol estimates
\begin{equation}\label{e:ab}
	\left| \frac{d^l}{d\theta^l} a(\theta) \right|\lesssim \theta^{-\frac{d-3}2-l}, \quad \left| \frac{d^l}{d\theta^l} b (\theta) \right| \lesssim \theta^{-\frac{d-1}2-l}, 
\end{equation}
for all integers $l\ge 0$. Moreover, since $\lambda$ is fixed, the mean value theorem and \eqref{e:common} imply
\[	c_0(n+\lambda)(N+\lambda)^{-\frac12} \simeq N^{\frac{d-1}2}, \quad c_0(n+\lambda) \left| (N+\lambda)^{-\frac12} - N^{-\frac12} \right| \simeq N^{\frac{d-3}2}.	\]

By these estimates, it suffices to estimate
the following two operators:
\begin{align*}
	\mathcal{A} f(\zeta) &\coloneqq N^{\frac{d-1}2} \int_{\mathbb{S}^d} e^{iN\theta_{\xi, \zeta}} a(\theta_{\xi, \zeta}) f(\xi) d\sigma(\xi), \\
	\mathcal{B} f(\zeta) &\coloneqq N^{\frac{d-3}2} \int_{\mathbb{S}^d} e^{iN\theta_{\xi, \zeta}} b(\theta_{\xi, \zeta}) f(\xi) d\sigma(\xi),
\end{align*}
for $\zeta\in\mathcal B_r^d$.

The higher-order terms in \eqref{e:besseldiff} can be reduced to operators of the same form. Indeed, applying the decomposition in \eqref{e:ker1-decomp} with $1/2$ replaced by $m+1/2$ introduces additional factors of $(N\theta)^{-m}$ in the amplitudes, up to uniformly bounded scalar factors. Since $N\theta\gtrsim1$ on the support of $\chi$, the symbol estimates \eqref{e:ab} remain valid. Thus, it suffices to estimate $\mathcal A$ and $\mathcal B$ using only the symbol estimates \eqref{e:ab} and the support conditions on the amplitudes.

To estimate these operators, we introduce a dyadic decomposition. Fix a smooth cutoff function $\beta\in C_0^\infty([1/2, 2])$ such that $0\le \beta(t)\le 1$ and $\sum_{m=-\infty}^\infty\beta(2^{-m}t)=1$ for all $t>0$, and define
\begin{gather*}
	a_m(\theta)= 2^{\frac{{d}-3}2m} a(\theta) \beta(2^{-m}\theta), \quad \mathcal{A}_m  f(\zeta) = N^{\frac{{d}-1}2} 2^{-\frac{{d}-3}2m} \int_{\mathbb{S}^d} e^{iN\theta_{\xi, \zeta}} a_m (\theta_{\xi, \zeta}) f(\xi) d\sigma(\xi), \\
	b_m(\theta)= 2^{\frac{{d}-1}2m} b(\theta) \beta(2^{-m}\theta), \quad \mathcal{B}_m f(\zeta) = N^{\frac{{d}-3}2} 2^{-\frac{{d}-1}2m} \int_{\mathbb{S}^d} e^{iN\theta_{\xi, \zeta}} b_m (\theta_{\xi, \zeta}) f(\xi) d\sigma(\xi).
\end{gather*}
Then 
\[	\mathcal{A} f= \sum_{(8N)^{-1} < 2^m < 80r} \mathcal{A}_m f, \quad  \mathcal{B} f =\sum_{(8N)^{-1}< 2^m < 80r} \mathcal{B}_m f.	\]
Using the parametrization \eqref{e:para}, write $\xi=\kappa(y)$ and $\zeta=\kappa(x)$, where $|y|\le20r$ and $|x|<r$. We then obtain
\[	\mathcal{A}_mf(\kappa(x))= N^{\frac{d-1}2} 2^{-\frac{d-3}2m} \int_{|y|\le 20r} e^{iN\phi_1(x,y)} a_m (\phi_1(x,y)) \tilde{f}(y) dy	\]
where $\tilde{f}(y)=\frac{f(\kappa(y))}{\sqrt{1-|y|^2}}$ for $|y|\le20r$, extended by zero outside this ball, and 
\[\phi_1(x,y)=\arccos \bigl(x\cdot y+\sqrt{(1-|x|^2)(1-|y|^2)}\bigr),\]
as defined in \eqref{e_phase}. Rescaling both variables by $2^m$ and using $\phi_1(2^m x,2^m y) =2^m\phi_{2^m}(x,y)$, we obtain
\[	\mathcal{A}_m f( \kappa(2^m x)) 
	= N^{\frac{d-1}2} 2^{\frac{d+3}2 m} \int_{|2^my|\le 20r} e^{iN2^m \phi_{2^m}(x,y)} a_m(2^m \phi_{2^m}(x,y)) \tilde f(2^my) dy. \]
Similarly, we have
\[	\mathcal{B}_m f(\kappa(2^m x)) = N^{\frac{d-3}2} 2^{\frac{d+1}2 m} \int_{|2^my|\le 20r} e^{iN2^m \phi_{2^m}(x,y)} b_m(2^m \phi_{2^m}(x,y)) \tilde f(2^my) dy.	\]

To apply Lemma \ref{l:osc} to the oscillatory integrals, we first verify the uniform bounds
\[	\sup_{m\in \mathbb Z, \, t\in \mathbb R} \left| \frac{d^l}{dt^l} a_m(2^mt)\right| \lesssim 1 , \quad  \sup_{m\in \mathbb Z, \, t\in \mathbb R} \left|\frac{d^l}{dt^l} b_m(2^mt)\right| \lesssim 1 ,	\]
for every nonnegative integer $l$. This follows from the product rule, the symbol estimates \eqref{e:ab}, and the support condition $\operatorname{supp}\beta\subset[1/2,2]$. The conclusion of Lemma \ref{l:osc} also holds for $L\ge1/8$, since the case $1/8\le L<1$ follows directly from Young's inequality. Thus, for $1\le p\le q\le \infty$ satisfying \eqref{e:bi-lin}, Lemma \ref{l:osc} yields
\begin{equation}\label{e:Am}
\begin{aligned}
	\|\mathcal{A}_mf\|_{L^q(\mathcal{B}_r^d)} 
	&\lesssim 2^\frac{dm}{q} \| \mathcal{A}_m f(\kappa (2^m x)) \|_{L^q(|x|\le r2^{-m})}  \\
	&\lesssim 2^\frac{dm}{q} N^{\frac{{d}-1}2} 2^{\frac{d+3}2 m} (N2^m)^{-\frac dq} \|\tilde f(2^m\cdot) \|_{L^p(\mathbb{R}^d)}  \\
	&\lesssim  N^{\frac{{d}-1}2-\frac{d} q} 2^{(\frac{{d}+3}2-\frac{d} p)m} \| f \|_{L^p(\mathbb{S}^d)}. 
\end{aligned}
\end{equation}
Similarly, we have
\begin{equation}\label{e:Bm}
	\|\mathcal{B}_mf\|_{L^q(\mathcal{B}_r^d)} \lesssim N^{\frac{d-3}2-\frac dq} 2^{(\frac{d+1}2-\frac dp)m} \| f \|_{L^p(\mathbb{S}^d)}.
\end{equation}

First, consider the case $d=2$. Taking $p=1$ and $q=\infty$ in \eqref{e:Am} and summing over $m$, we obtain
\[	\|\mathcal A f\|_{L^\infty(\mathcal B_r^2)}
\lesssim N^{\frac12} \sum_{1/N \lesssim 2^m \lesssim 1} 2^{\frac m2}\|f\|_{L^1(\mathbb S^2)}
\lesssim N^{\frac12}\|f\|_{L^1(\mathbb S^2)}.	\]
Similarly, \eqref{e:Bm} yields
\[	\|\mathcal B f\|_{L^\infty(\mathcal B_r^2)}
\lesssim N^{-\frac12} \sum_{1/N \lesssim 2^m \lesssim 1} 2^{-\frac m2}\|f\|_{L^1(\mathbb S^2)}
\lesssim \|f\|_{L^1(\mathbb S^2)}.	\]
Combining these estimates with the preceding reduction, we obtain
\[	\left\| \int_{(2N)^{-1}<\theta_{\xi,\zeta}<25r} K_{1,n}^2(\theta_{\xi,\zeta}) f(\xi)\,d\sigma(\xi) \right\|_{L^\infty_\zeta(\mathcal B_r^2)}
\lesssim N^{\frac12}\|f\|_{L^1(\mathbb S^2)},	\]
as required by \eqref{e:2d1inf}.

Next, let $d=3$. For $1\le p\le q\le \infty$ satisfying $2/q\le 1-1/p$ and $q> 10/3$, the estimates \eqref{e:Am} and \eqref{e:Bm} give
\begin{align*}
	\|\mathcal{A}\|_{p\to q}
	&\lesssim \sum_{1/N \lesssim 2^m \lesssim 1} N^{1-\frac3q} 2^{(3-\frac3p)m}  \lesssim \begin{cases}
	N^{1-\frac3q} &\text{if} \ \ p>1, \\
	N\log N &\text{if} \ \ p=1, 
\end{cases}
\end{align*}
and 
\begin{align*}
	\|\mathcal{B}\|_{p\to q}
	&\lesssim \sum_{1/N \lesssim 2^m \lesssim 1} N^{-\frac3q} 2^{(2-\frac3p)m} 
	\lesssim \begin{cases}
	N^{-\frac3q} &\text{if} \ \ p>3/2, \\
	N^{-\frac3q} \log N &\text{if} \ \ p=3/2, \\
	N^{3(\frac1p-\frac1q)-2} &\text{if} \ \ p<3/2,
\end{cases}
\end{align*}
respectively. Since the bound for $\mathcal A$ dominates that for $\mathcal B$, we obtain 
\[	\left\| \int_{(2N)^{-1}<\theta_{\xi,\zeta}<25r} K_{1,n}^3 (\theta_{\xi, \zeta}) f(\xi) \, d\sigma(\xi)\right\|_{L_\zeta^q (\mathcal B_r^3)} \lesssim \begin{cases}
	N^{1-\frac3q} \| f \|_{L^p(\mathbb{S}^3)} &\text{if} \ \ p>1, \\
	N\log N \| f \|_{L^1(\mathbb{S}^3)} &\text{if} \ \ p=1 
\end{cases}	\]
whenever $1\le p\le q\le \infty$ satisfies $2/q\le 1-1/p$ and $q> 10/3$. These bounds match \eqref{e:3d1inf} for $j=1$, except at $(p,q)=(1, \infty)$.

To handle the endpoint $(p,q)=(1,\infty)$, we use the pointwise bounds for the amplitudes. Indeed, when $d=3$, \eqref{e:ab} gives
\[	|a(\theta)|\lesssim 1, \quad  |b(\theta)|\lesssim \theta^{-1}.	\]
Since $\chi$ is supported where $\theta\gtrsim N^{-1}$, it follows that
\[	\|\mathcal A f\|_{L^\infty(\mathcal B_r^3)} + \|\mathcal B f\|_{L^\infty(\mathcal B_r^3)} \lesssim N\|f\|_{L^1(\mathbb S^3)}.	\]
Thus, together with the previously established bounds for the remaining terms, we obtain \eqref{e:3d1inf} for $j=1$ also at $(p,q)=(1,\infty)$.

Finally, suppose $d\ge 4$. For $1\le p\le q\le \infty$ satisfying \eqref{e:bi-lin}, the estimates \eqref{e:Am} and \eqref{e:Bm} give 
\begin{equation}\label{e:A-str1}
	\|\mathcal{A}\|_{p\to q}
	\lesssim \begin{cases}
	N^{\frac{d-1}2-\frac dq}  &\text{if} \ \ p >\frac{2d}{d+3}, \\
	N^{\frac{d-1}2-\frac dq} \log N &\text{if} \ \ p =\frac{2d}{d+3}, \\
	N^{d(\frac1p-\frac1q)-2} &\text{if} \ \ p <\frac{2d}{d+3},
	\end{cases}
\end{equation}
and 
\begin{equation}\label{e:B-str1}
	\|\mathcal{B}\|_{p\to q} 
	\lesssim \begin{cases}
	N^{\frac{d-3}2-\frac dq} &\text{if} \ \ p >\frac{2d}{d+1}, \\
	N^{\frac{d-3}2-\frac dq} \log N &\text{if} \ \ p =\frac{2d}{d+1}, \\
	N^{d(\frac1p-\frac1q)-2} &\text{if} \ \ p <\frac{2d}{d+1},
	\end{cases}
\end{equation}
respectively. As in the two- and three-dimensional cases, the  bounds for $\mathcal{A}$ dominate those for $\mathcal{B}$. Hence, in particular, we obtain
\begin{equation} \label{e:K1d1inf}
	\left\| \int_{(2N)^{-1}<\theta_{\xi,\zeta}<25r} K_{1,n}^d (\theta_{\xi, \zeta}) f(\xi)\, d\sigma(\xi)\right\|_{L_\zeta^\infty (\mathcal B_r^d)} \lesssim N^{d-2} \|f\|_{L^1(\mathbb{S}^d)},
\end{equation}
which agrees with the estimate \eqref{e:goal1}. 

To remove the logarithmic loss at $p=2d/(d+3)$, we apply Bourgain's summation trick. For $(1/p, 1/q)\in [A_2^d, B_2^d]$, we restrict the input functions to the smaller $L^{p,1}$-space. At $B_2^d$, we choose two nearby exponent pairs on the line $\frac1q=\frac{d-1}{d+1}(1-\frac1p)$, lying on opposite sides of $B_2^d$. The corresponding powers of $2^m$ in \eqref{e:Am} have opposite signs. Thus, the first part of Lemma \ref{l:bourgain} gives
\begin{equation}\label{e:Amd}
	\|\mathcal{A} f\|_{L^{\frac{2d(d+1)}{(d-1)(d-3)}, \infty}(\mathcal B_r^d)} \lesssim N^{\frac{2(d-1)}{d+1}} \|f\|_{L^{\frac{2d}{d+3},1}(\mathbb{S}^d)}.
\end{equation}
For $(1/p,1/q)\in[A_2^d,B_2^d)$, the inequality in \eqref{e:bi-lin} relating $p$ and $q$ is strict. Hence, we may perturb $1/p$ in both directions while keeping $q$ fixed. The second part of Lemma \ref{l:bourgain} then yields
\begin{equation}\label{e:Amd-wk}
	\| \mathcal{A} f\|_{L^{q}(\mathcal B_r^d)} \lesssim N^{\frac{d-1}2-\frac{d} q} \| f \|_{L^{p,1}(\mathbb{S}^d)}
\end{equation}
for $(1/p, 1/q)\in [A_2^d, B_2^d)$. Combining the estimates \eqref{e:Amd} and \eqref{e:B-str1} for $(1/p, 1/q)=B_2^d$, we deduce
\begin{equation}\label{e:K1rwk}
	\left\| \int_{(2N)^{-1}<\theta_{\xi,\zeta}<25r} K_{1,n}^d (\theta_{\xi, \zeta}) f(\xi)\, d\sigma(\xi) \right\|_{L_{\zeta}^{\frac{2d(d+1)}{(d-1)(d-3)},\infty}(\mathcal B_r^d)} \lesssim N^{\frac{2(d-1)}{d+1}} \|f\|_{L^{\frac{2d}{d+3},1}(\mathbb{S}^d)}.
\end{equation}
In a similar manner, it follows from \eqref{e:Amd-wk} and \eqref{e:B-str1} that 
\begin{equation}\label{e:K1wk}
	\left\| \int_{(2N)^{-1}<\theta_{\xi,\zeta}<25r} K_{1,n}^d (\theta_{\xi, \zeta}) f(\xi)\, d\sigma(\xi) \right\|_{L_\zeta^q(\mathcal B_r^d)} \lesssim N^{\frac{{d}-1}2-\frac{d} q} \|f\|_{L^{p,1}(\mathbb{S}^d)}
\end{equation}
for $(1/p, 1/q)\in [A_{2}^d, B_{2}^d)$. Together with the previously treated terms, these estimates establish \eqref{e:goal1}, \eqref{e:goal-rest1}, and \eqref{e:goal-wk1} for $j=1$.

We now turn to the remaining kernels $K_{j,n}^d$, $j=2,3,4$. As before, we use the asymptotic expansion \eqref{e:bessel}. The remainder terms are bounded by
\[	CN^{\frac{d-3}{2}-M}\theta^{-\frac{d-1}{2}-M}.	\]
Arguing as in \eqref{r-t1} and applying Young's inequality, we obtain the bound $N^{d(1/p-1/q)-2}\|f\|_{L^p}$ for their contributions to the $L^q$-norm. By \eqref{e:c0diff} and \eqref{e:common}, the oscillatory terms arising from $K_{2,n}^d$ are of the form
\begin{equation}\label{e:k2-trunc}
N^{\frac{d-3}{2}}e^{\pm iN\theta} b_{2,n}^{\pm}(\theta),
\end{equation}
where
\[	\left|\frac{d^k}{d\theta^k} b_{2,n}^{\pm}(\theta)	\right| \lesssim_k\theta^{-\frac{d-1}{2}-k}.	\]
The same representation and symbol estimates hold for the oscillatory terms arising from $K_{3,n}^d$ and $K_{4,n}^d$. Indeed, $c_l(n+\lambda),c_l(n) \lesssim N^{\frac d2-l}$ for $l\ge1$, and the factors $e^{\pm i\lambda\theta}$ can be absorbed into the amplitudes.

Consequently, for $j=2,3,4$, the corresponding convolution operators satisfy the same dyadic estimates as $\mathcal B$. For $d\ge4$, taking $p=1$, $q=\infty$, or $p=2d/(d+3)$ with $q\ge 2d(d+1)/((d-1)(d-3))$, we obtain \eqref{e:goal1}, \eqref{e:goal-rest1}, and \eqref{e:goal-wk1} for $j=2,3,4$, using the standard Lorentz embeddings where necessary. For $d=3$, the same bounds yield \eqref{e:3d1inf} for $j=2,3,4$ throughout $[A_1^3,B_1^3,E]$. At $p=3/2$, the logarithmic factor is absorbed by the additional power of $N$ in the required bound. In particular, combining the small-angle estimates in Proposition \ref{p_ptker} with the pointwise bounds for the oscillatory and remainder terms, we have
\[	\sup_{0\le\theta\le25r} |K_{j,n}^3(\theta)|\lesssim N, \quad j=1,2,3,4.	\]
Finally, when $d=2$, we have $K_{3,n}^2=K_{4,n}^2=0$, while the estimate for $K_{2,n}^2$ with $p=1$ and $q=\infty$ gives \eqref{e:2d1inf}.

This completes the proof of Proposition \ref{p:ets}. Together with the estimates for $\mathcal E_n^d$ and the case $\operatorname{supp} f\subset\mathbb S_0^d$, this proves Proposition \ref{l:ets}. The desired upper bounds now follow by the reductions described at the beginning of this section.

\section{Proof of the lower bounds} \label{sec_low}
We now prove the sharpness of the estimates \eqref{e:diff}. That is, for every fixed positive even integer $\lambda$ and $(1/p,1/q)\in \mathfrak R$, we show that
\begin{align}
\|\Pi_{n+\lambda}^{d} -\Pi_n^{d} \|_{p\to q}&\gtrsim  n^{{d}(\frac1p-\frac1q)-2},\label{e:lower3}\\
\|\Pi_{n+\lambda}^{d} -\Pi_n^{d} \|_{p\to q}&\gtrsim n^{\frac{{d}-1}{2}(\frac1p-\frac1q)}, \label{e:lower1}\\
\|\Pi_{n+\lambda}^{d} -\Pi_n^{d} \|_{p\to q}&\gtrsim n^{\frac{{d}-1}{2}-\frac {d} q},\label{e:lower2} \\
\label{e:lower4}
\|\Pi_{n+\lambda}^{d} -\Pi_n^{d} \|_{p\to q} &\gtrsim n^{\frac{d} p-\frac{d+1}{2}},
\end{align}
for all sufficiently large $n$. 

By duality, the estimates  \eqref{e:lower2} and \eqref{e:lower4} are equivalent. Indeed, since $\Pi_n^d$ and $\Pi_{n+\lambda}^d$ are orthogonal projections, their difference is self-adjoint. Therefore,
\[	\|\Pi_{n+\lambda}^d-\Pi_n^d\|_{p\to q}=\|\Pi_{n+\lambda}^d-\Pi_n^d\|_{q'\to p'}.	\]
Applying \eqref{e:lower2} with $(p,q)$ replaced by $(q',p')$, we get
\[	\|\Pi_{n+\lambda}^d-\Pi_n^d\|_{p\to q} \gtrsim n^{\frac{d-1}{2}-\frac{d}{p'}}=n^{\frac dp-\frac{d+1}{2}},	\]
which is \eqref{e:lower4}. Hence, it suffices to prove \eqref{e:lower3}, \eqref{e:lower1}, and \eqref{e:lower2}.

\subsection{Near-diagonal lower bound}
We first establish a lower bound for the difference of the zonal kernels near the diagonal. We claim that there exists a constant $c>0$, independent of $n$, such that
\begin{equation}\label{e:zonal_lower}
\mathbf Z_{n+\lambda}^d(\cos\theta) -\mathbf Z_n^d(\cos\theta) \gtrsim N^{d-2}
\end{equation}
whenever $0\le\theta\le cN^{-1}$ and $n$ is sufficiently large.

To prove this, set 
\[	\nu=\frac{d-2}{2}.	\] 
For convenience, we write
\[	F_\mu(t)=t^{-\mu}J_\mu(t),	\]
and extend $F_\mu$ continuously to $t=0$. The small-argument expansion of $J_\mu$ and the identity $\frac{d}{dt} (t^{-\mu}J_\mu(t)) =-t^{-\mu}J_{\mu+1}(t)$ imply
\[	F_\mu(0)=\frac{2^{-\mu}}{\Gamma(\mu+1)}>0, \quad  F_\mu'(t)=O(t)	\]
as $t\to 0+$, for every $\mu\ge0$.

Referring to \eqref{def_hcl}, we also set
\[	H(\theta)=\theta^\nu h(\theta), \quad Q_n=\frac{N\Gamma(n+d-1)}{\Gamma(n+1)}=c_l(n)N^{\nu+l} \ \ (l\ge 0).	\]
The function $H$ extends to a smooth, strictly positive function near $\theta=0$. Moreover,
\[	Q_n= \left(n+\frac{d-1}{2}\right) \prod_{k=1}^{d-2}(n+k).	\]
Since $Q_n$ is a monic polynomial in $n$ of degree $d-1$, the mean value theorem gives
\begin{equation}\label{e:Qdiff}
Q_{n+\lambda}-Q_n =(d-1)\lambda N^{d-2} +O(N^{d-3})\simeq N^{d-2}.
\end{equation}

Returning to the Frenzen--Wong expansion \eqref{e:Z_asym}, we choose $m=d$. We can rewrite the expansion as
\[	\mathbf Z_n^d(\cos\theta)=H(\theta)Q_n\left[\sum_{l=0}^{d-1}A_l(\theta)\theta^lF_{\nu+l}(N\theta)+R_{n,d}(\theta)\right],	\]
where $R_{n,d}(\theta)=O(N^{-d})$ uniformly for $0\le\theta\le25r$.

Suppose that $0\le\theta\le cN^{-1}$, where $c>0$ is sufficiently small. The contribution from the term $l=0$ to the difference of the kernels is
\[
\begin{aligned}
&Q_{n+\lambda} F_\nu((N+\lambda)\theta)-Q_nF_\nu(N\theta)\\
&=(Q_{n+\lambda}-Q_n)F_\nu(N\theta)+Q_{n+\lambda} \bigl[ F_\nu((N+\lambda)\theta)-F_\nu(N\theta)\bigr].
\end{aligned}
\]
By \eqref{e:Qdiff} and the positivity of $F_\nu$ near the origin, the first term is bounded below by $k_0N^{d-2}$ for some $k_0>0$. On the other hand, the mean value theorem and $F_\nu'(t)=O(t)$ yield
\[	Q_{n+\lambda} \left| F_\nu((N+\lambda)\theta) -F_\nu(N\theta) \right|
\lesssim N^{d-1}\lambda\theta(N\theta+\lambda\theta)
\lesssim \lambda c^2N^{d-2}.	\]
Choosing $c$ sufficiently small, we conclude that the contribution from $l=0$ is bounded below by $k_1N^{d-2}$ for some $k_1>0$.

For each $1\le l\le d-1$, the same argument and the boundedness of $F_{\nu+l}$ and its derivative near the origin give
\[	|A_l(\theta)\theta^l|\left| Q_{n+\lambda} F_{\nu+l}((N+\lambda)\theta) -Q_nF_{\nu+l}(N\theta) \right| \lesssim N^{d-3},	\]
since the functions $A_l$ are bounded near $\theta=0$. Finally, the remainder terms contribute at most $O(N^{-1})$, since $Q_nR_{n,d}=O(N^{-1})$. Combining these estimates and using the positivity of $H$ near the origin proves \eqref{e:zonal_lower}.

Let
\[	B_n= \mathbb B_{\rho_1}^d (e_{d+1},c/(4N)), \quad f_n=\mathbf1_{B_n}.	\]
If $\xi,\zeta\in B_n$, then $\theta_{\xi,\zeta}\le c/(2N)$. Hence \eqref{e:zonal_lower} gives
\[
\begin{aligned}
(\Pi_{n+\lambda}^d-\Pi_n^d) f_n(\zeta)
&=\int_{B_n} \bigl[ \mathbf Z_{n+\lambda}^d (\cos\theta_{\xi,\zeta}) -\mathbf Z_n^d (\cos\theta_{\xi,\zeta}) \bigr]\,d\sigma(\xi)\\
&\gtrsim N^{d-2}\sigma(B_n) \gtrsim N^{-2}
\end{aligned}
\]
for every $\zeta\in B_n$.

Since $\sigma(B_n)\simeq N^{-d}$, we have
\[	\|f_n\|_{L^p(\mathbb S^d)} \simeq N^{-d/p}, \quad
\|(\Pi_{n+\lambda}^d-\Pi_n^d)f_n\|_{L^q(\mathbb S^d)} \gtrsim N^{-2-d/q}.	\]
Consequently,
\[	\|\Pi_{n+\lambda}^d-\Pi_n^d\|_{p\to q}
\gtrsim N^{d(\frac1p-\frac1q)-2},	\]
which proves \eqref{e:lower3}.

\subsection{Lower bound via Gaussian beams}
As in \cite[Section 4]{MR3888581}, we use a Gaussian beam. Consider
\[	h_n(\eta) =(\eta_1+i\eta_2)^n, \quad \eta\in\mathbb S^d.	\]
Since $h_n\in\mathcal H_n^d$ and $\lambda>0$, orthogonality gives
\[	(\Pi_{n+\lambda}^d-\Pi_n^d)h_n=-h_n.	\]

For every $1\le s\le\infty$, we have
\[	\|h_n\|_{L^s(\mathbb S^d)} \simeq n^{-\frac{d-1}{2s}},	\]
with the usual convention when $s=\infty$. Indeed, writing $\eta'=(\eta_3,\ldots,\eta_{d+1})$, we parametrize $\mathbb S^d$ up to a set of measure zero by
\[	\eta=\bigl(\sqrt{1-|\eta'|^2}\cos t, \sqrt{1-|\eta'|^2}\sin t,\eta'\bigr), \quad 0\le t<2\pi,\quad |\eta'|<1.	\]
In these coordinates, we have $d\sigma(\eta)=dt\,d\eta'$ and $|h_n(\eta)|^2=(1-|\eta'|^2)^n$. Thus, for $1\le s<\infty$,
\[	\|h_n\|_{L^s(\mathbb S^d)}^s =2\pi\int_{|\eta'|<1} (1-|\eta'|^2)^{ns/2}\,d\eta' \simeq n^{-\frac{d-1}{2}}.	\]
For $s=\infty$, the norm is exactly one.

It follows that
\[	\|\Pi_{n+\lambda}^d-\Pi_n^d\|_{p\to q}
\ge \frac{\|(\Pi_{n+\lambda}^d-\Pi_n^d)h_n\|_q}{\|h_n\|_p}=\frac{\|h_n\|_q}{\|h_n\|_p}
\gtrsim n^{\frac{d-1}{2}(\frac1p-\frac1q)}.	\]
This proves \eqref{e:lower1}.

\subsection{Fixed-angle lower bound}
We adapt the fixed-angle argument in \cite[Section 4]{MR3888581} to the difference of projections. Let
\[	\gamma_d=\frac{(d-1)\pi}{4}.	\]
Using the Frenzen--Wong expansion \eqref{e:asymp} with $m=d$, the notation in \eqref{def_hcl} (in particular, $c_0(n)=N^{d/2}(1+O(N^{-1}))$), and the large-argument asymptotics of Bessel functions, we obtain
\begin{equation}\label{e:zonal_far}
\mathbf Z_n^d(\cos\theta) =C_dN^{\frac{d-1}{2}} (\sin\theta)^{-\frac{d-1}{2}} \cos(N\theta-\gamma_d)+O(N^{\frac{d-3}{2}})
\end{equation}
uniformly for $\theta$ in any fixed compact subinterval of $(0,\pi)$, where $C_d>0$ depends only on $d$.

Since $\lambda$ is fixed,  the mean value theorem gives
\[	(N+\lambda)^{\frac{d-1}{2}} -N^{\frac{d-1}{2}} =O(N^{\frac{d-3}{2}}).	\]
Thus, subtracting the two expansions in \eqref{e:zonal_far} and using the identity $\cos \alpha-\cos \beta =-2\sin\frac{\alpha-\beta}{2}\sin\frac{\alpha+\beta}{2}$, we obtain
\begin{equation}\label{e:zonal_far_diff}
\begin{aligned}
&\mathbf Z_{n+\lambda}^d(\cos\theta)-\mathbf Z_n^d(\cos\theta)\\
&=-2C_dN^{\frac{d-1}{2}}(\sin\theta)^{-\frac{d-1}{2}} \sin\left(\frac{\lambda\theta}{2}\right) \sin\left( (N+\frac\lambda2)\theta-\gamma_d \right) +O(N^{\frac{d-3}{2}}),
\end{aligned}
\end{equation}
uniformly on the same compact subintervals.

Choose a fixed closed interval $I\subset(0,\pi)$ of positive length and $\delta>0$ such that
\[	\sin\left(\frac{\lambda\theta}{2}\right) \ge\delta \quad\text{for all }\theta\in I.	\]
Such an interval exists for every fixed positive $\lambda$. Define
\[	\Sigma_n= \left\{ \xi\in\mathbb S^d\colon
\theta_{\xi,e_{d+1}}\in I, \  \sin\left((N+\frac\lambda2)\theta_{\xi, e_{d+1}}-\gamma_d \right)\le -\frac34 \right\}.	\]
By the periodicity of the sine function and the spherical polar coordinate formula, 
\[	\sigma(\Sigma_n)\gtrsim 1 	\]
for all sufficiently large $n$. In particular,
\[	\|\mathbf1_{\Sigma_n}\|_{L^p(\mathbb S^d)} \simeq 1	\]
for every $1\le p\le\infty$.

We claim that there exists a sufficiently small constant $c>0$ such that
\[	\mathbf Z_{n+\lambda}^d (\cos\theta_{\xi,\zeta}) -\mathbf Z_n^d (\cos\theta_{\xi,\zeta}) \gtrsim N^{\frac{d-1}{2}}	\]
whenever $\xi\in\Sigma_n$ and $\theta_{\zeta,e_{d+1}}\le cN^{-1}$.

Indeed, writing $\theta=\theta_{\xi,\zeta}$ and $\theta_0=\theta_{\xi,e_{d+1}}$, the geodesic triangle inequality gives
\[	|\theta-\theta_0|\le cN^{-1}.	\]
Since $\theta_0\in I$ and $\sin(\lambda\theta_0/2)\ge\delta$, the mean value theorem yields
\[	\sin\left(\frac{\lambda\theta}{2}\right) \ge \delta-\frac{\lambda c}{2N} \ge\frac{\delta}{2}	\]
for all sufficiently large $n$.

On the other hand, writing $\omega_n=N+\lambda/2$, we have
\[	\sin(\omega_n\theta-\gamma_d) \le \sin(\omega_n\theta_0-\gamma_d) +\omega_n|\theta-\theta_0| \le-\frac34+2c \le-\frac12,	\]
provided that $c\le1/8$ and $n$ is sufficiently large.

Moreover, $\theta$ belongs to a fixed compact subinterval of $(0,\pi)$ containing $I$ in its interior, so the expansion \eqref{e:zonal_far_diff} applies uniformly. Consequently,
\[	\mathbf Z_{n+\lambda}^d(\cos\theta) -\mathbf Z_n^d(\cos\theta) \ge \frac{C_d\delta}{2} N^{\frac{d-1}{2}} -O(N^{\frac{d-3}{2}}) \gtrsim N^{\frac{d-1}{2}}	\]
for all sufficiently large $n$, as claimed.

Now let
\[	f_n=\mathbf1_{\Sigma_n}, \quad B_n=\mathbb B_{\rho_1}^d (e_{d+1},cN^{-1}).	\]
For every $\zeta\in B_n$, we obtain
\[
\begin{aligned}
(\Pi_{n+\lambda}^d-\Pi_n^d)f_n(\zeta)
&=\int_{\Sigma_n} \bigl[ \mathbf Z_{n+\lambda}^d (\cos\theta_{\xi,\zeta}) -\mathbf Z_n^d (\cos\theta_{\xi,\zeta}) \bigr]\,d\sigma(\xi)\\
&\gtrsim N^{\frac{d-1}{2}}\sigma(\Sigma_n)\\
&\gtrsim N^{\frac{d-1}{2}}.
\end{aligned}
\]
Since $\sigma(B_n)\simeq N^{-d}$, it follows that
\[	\|(\Pi_{n+\lambda}^d-\Pi_n^d)f_n\|_{L^q(\mathbb S^d)} \gtrsim N^{\frac{d-1}{2}-\frac dq}.	\]
Together with $\|f_n\|_{L^p}\simeq1$, this proves \eqref{e:lower2}.

\subsection{Failure of strong-type endpoint estimates}
We briefly recall the Bochner--Riesz operators of negative order and their $L^p\to L^q$ estimates. For $\alpha>-1$, the Bochner--Riesz operator $\mathcal{R}_\alpha^d$ on $\mathbb R^d$ is defined by
\[	\widehat{\mathcal{R}_\alpha^d f}(\xi) =\frac{(1-|\xi|^2)_+^\alpha} {\Gamma(\alpha+1)}\widehat f(\xi),  \quad \xi \in \mathbb R^d,	\]
where $\widehat f(\xi)=\int_{\mathbb R^d}e^{-ix\cdot\xi}f(x)\,dx$. The definition extends to $\alpha\le-1$ by analytic continuation in the sense of distributions. In particular,
\[	\widehat{\mathcal{R}_{-1}^df}(\xi) =\delta(1-|\xi|^2)\widehat f(\xi), \quad \widehat{\mathcal{R}_{-2}^df}(\xi) =\delta'(1-|\xi|^2)\widehat f(\xi),	\]
where $\delta$ denotes the Dirac delta distribution and $\delta'$ its derivative.

The $L^p\to L^q$ boundedness of Bochner--Riesz operators of negative order has been extensively studied. For $-(d+1)/2<\alpha<0$, B{\"o}rjeson \cite{Borjeson1986} proved that the boundedness
\[	\mathcal{R}_\alpha^d \colon L^p(\mathbb R^d) \to L^q(\mathbb R^d)	\]
requires
\begin{equation}\label{e:br_necessary}
\frac1p>\frac{d-1-2\alpha}{2d}, \quad
\frac1q<\frac{d+1+2\alpha}{2d}, \quad
\frac1p-\frac1q\ge\frac{-2\alpha}{d+1}.
\end{equation}
These necessary conditions are conjectured to be sufficient in general, and the sharp boundedness range has been established for certain ranges of $\alpha$, including $\alpha=-2$ when $d\ge4$. For more results on the corresponding sufficiency problem, see \cite{Bak97,MR2101218,MR4076079} and the references therein.

In particular, when $\alpha=-2$ and $d\ge 4$, \eqref{e:br_necessary} becomes
\begin{equation}\label{e:br_necessary2}
\frac1p>\frac{d+3}{2d}, \quad
\frac1q<\frac{d-3}{2d}, \quad
\frac1p-\frac1q\ge\frac4{d+1},
\end{equation}
which is equivalent to $(1/p,1/q)\in \mathcal{P}_2^d$. To prove Proposition \ref{p:endpoint_strong}, we use the following rescaling lemma, analogous to \cite[Lemma 4.2]{MR3888581}.

\begin{lemma}\label{l:br_transfer}
Let $d\ge4$, let $\lambda$ be a fixed positive integer, and  let $1\le p<\infty$ and $1\le q\le\infty$. Suppose that
\[	\|\Pi_{n+\lambda}^d-\Pi_n^d\|_{p\to q} \lesssim n^{d(\frac1p-\frac1q)-2}	\]
for all sufficiently large $n$. Then the Bochner--Riesz operator $\mathcal{R}_{-2}^d$ is bounded from $L^p(\mathbb R^d)$ to $L^q(\mathbb R^d)$.
\end{lemma}

\begin{proof}
We adapt the rescaling argument in \cite[Lemma 4.2]{MR3888581}. Define $T_n=\Pi_{n+\lambda}^d-\Pi_n^d$ and set
\[	\nu=\frac{d-2}{2}, \quad N=n+\frac{d-1}{2}	\]
as before. Recall that
\[	F_\nu(t)=t^{-\nu}J_\nu(t), \quad H(\theta)=\theta^\nu h(\theta), \quad Q_n=\frac{N\Gamma(n+d-1)}{\Gamma(n+1)}.	\]

For $|x|<n$, define
\[	\kappa_n(x)= \left(\frac{x}{n}, \sqrt{1-\frac{|x|^2}{n^2}}\right) \in\mathbb S^d.	\]
Writing
\[	\theta_n(x,y) =\arccos(\kappa_n(x)\cdot\kappa_n(y)),	\]
we have
\[	n\theta_n(x,y)=|x-y|+O_R(n^{-2})	\]
uniformly for $x,y\in B^d(0,R)$ as $n\to \infty$, for every fixed $R>0$. Indeed, this follows from
\[	|\kappa_n(x)-\kappa_n(y)| =\frac{|x-y|}{n}(1+O_R(n^{-2}))	\]
and the identity
\[	2\sin\left(\frac{\theta_n(x,y)}2\right) =|\kappa_n(x)-\kappa_n(y)|.	\]

We now show that
\begin{equation}\label{e:br_kernel_limit}
n^{2-d}\big[ \mathbf Z_{n+\lambda}^d (\cos\theta_n(x,y)) -\mathbf Z_n^d (\cos\theta_n(x,y)) \big]\to K_\lambda(x-y)
\end{equation}
as $n\to \infty$, where
\[	K_\lambda(z) =\lambda H(0)\left[ (d-1)F_\nu(|z|) +|z|F_\nu'(|z|) \right].	\]
Indeed, the Frenzen--Wong expansion \eqref{e:asymp} with $m=d$ gives
\[	\mathbf Z_n^d(\cos\theta) =H(\theta)Q_n \left[ \sum_{l=0}^{d-1} A_l(\theta)\theta^l F_{\nu+l}(N\theta) +R_{n,d}(\theta) \right],	\]
where $A_0=1$ and $R_{n,d}(\theta)=O(N^{-d})$ uniformly near $\theta=0$. By \eqref{e:Qdiff},
\[	n^{2-d}(Q_{n+\lambda}-Q_n) \to (d-1)\lambda, \quad n^{1-d}Q_{n+\lambda} \to 1.	\]
For $\theta=\theta_n(x,y)$, we also have
\[	n\left[ F_\nu((N+\lambda)\theta) -F_\nu(N\theta) \right]=\lambda n\theta \int_0^1 F_\nu'((N+t\lambda)\theta)\,dt \to \lambda |x-y|F_\nu'(|x-y|).	\]
Consequently,
\[
\begin{aligned}
&n^{2-d}\big[ Q_{n+\lambda}F_\nu((N+\lambda)\theta) -Q_nF_\nu(N\theta) \big]\\
&= n^{2-d}\left\{(Q_{n+\lambda}-Q_n)F_\nu(N\theta) +Q_{n+\lambda} \bigl[ F_\nu((N+\lambda)\theta) -F_\nu(N\theta) \bigr]\right\}\\
&\to \lambda\big[ (d-1)F_\nu(|x-y|) +|x-y|F_\nu'(|x-y|) \big].
\end{aligned}
\]
Since $\theta=O_R(n^{-1})$ and $F_{\nu+l}$ and its derivative are bounded on compact intervals, the same argument as in the proof of \eqref{e:lower3} shows that the terms with $l\ge1$ contribute $O_R(n^{d-3})$ to the kernel difference. The remainder terms contribute $O(n^{-1})$.

Now suppose that
\[	\|T_n\|_{p\to q} \lesssim n^{d(\frac1p-\frac1q)-2}	\]
for all sufficiently large $n$. Let $f,g\in C_0^\infty(\mathbb R^d)$. For sufficiently large $n$, define functions $f_n,g_n$ on $\mathbb S^d$ by
\[	f_n(\kappa_n(x))=f(x), \quad g_n(\kappa_n(x))=g(x),	\]
and extend them by zero outside the northern hemisphere.

Since
\[	d\sigma(\kappa_n(x)) =\frac{n^{-d}}{\sqrt{1-|x/n|^2}} \, dx,	\]
we have
\[	\|f_n\|_{L^p(\mathbb S^d)} \lesssim n^{-d/p} \|f\|_{L^p(\mathbb R^d)}, \quad \|g_n\|_{L^{q'}(\mathbb S^d)} \lesssim n^{-d/q'} \|g\|_{L^{q'}(\mathbb R^d)}.	\]
Thus, by the assumed estimate,
\[	n^{d+2} \left|\int_{\mathbb S^d} T_nf_n(\xi)\overline{g_n(\xi)}d\sigma(\xi)\right|
\lesssim \|f\|_{L^p(\mathbb R^d)} \|g\|_{L^{q'}(\mathbb R^d)}.	\]
On the other hand, choose $R>0$ such that $f$ and $g$ are supported in $B^d(0,R)$. For $n>R$, the change of variables given by $\kappa_n$ yields
\[
\begin{aligned}
n^{d+2}\int_{\mathbb S^d} T_nf_n(\xi)\overline{g_n(\xi)}\,d\sigma(\xi)
=\int_{B^d(0,R)}\int_{B^d(0,R)} n^{2-d} &\left[ \mathbf Z_{n+\lambda}^d(\cos\theta_n(x,y)) -\mathbf Z_n^d(\cos\theta_n(x,y)) \right] \\
&\times\frac{f(y)\overline{g(x)}}{\sqrt{(1-|y/n|^2)(1-|x/n|^2)}}\,dy\,dx.
\end{aligned}
\]
By the locally uniform convergence in \eqref{e:br_kernel_limit}, the right-hand side converges to
\[	\int_{\mathbb R^d}\int_{\mathbb R^d} K_\lambda(x-y)f(y)\overline{g(x)}\,dy\,dx.	\]
Taking the supremum over $g\in C_0^\infty(\mathbb R^d)$ with $\|g\|_{L^{q'}}\le1$, we obtain
\[	\|K_\lambda*f\|_{L^q(\mathbb R^d)} \lesssim \|f\|_{L^p(\mathbb R^d)}.	\]

It remains to relate convolution with $K_\lambda$ to the Bochner--Riesz operator $\mathcal{R}_{-2}^d$. Recall the identity
\[	\int_{\mathbb S^{d-1}} e^{iz\cdot\omega}\,d\sigma(\omega) =(2\pi)^{d/2}F_\nu(|z|), \quad z\in \mathbb{R}^d.	\]
Differentiating with respect to the radius gives
\[	\left.\frac{d}{d\rho}\right|_{\rho=1} \left[\rho^{d-1} F_\nu(\rho|z|)\right] = (d-1)F_\nu(|z|)+|z|F_\nu'(|z|).	\]
Hence, we obtain
\[
\begin{aligned}
K_\lambda(z)
&=\frac{\lambda H(0)}{(2\pi)^{d/2}} \left.\frac{d}{d\rho}\right|_{\rho=1} \Bigg[ \rho^{d-1} \int_{\mathbb S^{d-1}} e^{i\rho z\cdot\omega} \,d\sigma(\omega) \Bigg]
=\frac{\lambda}{(2\pi)^d} \int_{\mathbb R^d} e^{iz\cdot \xi} \left.\frac{d}{d\rho}\right|_{\rho=1} \delta(|\xi|-\rho) \, d\xi.
\end{aligned}
\]
Thus, the Fourier transform of the limiting kernel is, up to a constant factor, the derivative of spherical surface measure with respect to the radius. 

For $\rho>0$, the distributional identity $\delta(|\xi|-\rho) =2\rho\,\delta(\rho^2-|\xi|^2)$ implies
\[	\left.\frac{d}{d\rho}\right|_{\rho=1} \delta(|\xi|-\rho)= 2\delta(1-|\xi|^2) +4\delta'(1-|\xi|^2).	\]
Hence
\[	\widehat K_\lambda(\xi) =\lambda \left.\frac{d}{d\rho}\right|_{\rho=1} \delta(|\xi|-\rho) =\lambda \left[ 4\delta'(1-|\xi|^2)+2\delta(1-|\xi|^2)\right].	\]
Choose $\chi\in C_0^\infty(\mathbb R)$ such that $\chi=1$ near $0$ and $\operatorname{supp}\chi\subset(-1/2,1/2)$. Set
\[	a(\xi) =\chi(1-|\xi|^2) \left(1+\frac{1-|\xi|^2}{2}\right),	\]
and let $a(D)$ denote the Fourier multiplier with symbol $a$. By the identities $t\delta(t)=0$ and $t\delta'(t)=-\delta(t)$,  we obtain
\[	a(\xi)\widehat K_\lambda(\xi) =4\lambda\, \delta'(1-|\xi|^2).	\]
Therefore,
\[	a(D)(K_\lambda*f)=4\lambda \mathcal{R}_{-2}^df.	\]
Since $a\in C_0^\infty(\mathbb R^d)$, the multiplier $a(D)$ is bounded on $L^q(\mathbb R^d)$ for every $1\le q\le\infty$. Consequently,
\[	\|\mathcal{R}_{-2}^df\|_{L^q(\mathbb R^d)}
\lesssim \|K_\lambda*f\|_{L^q(\mathbb R^d)}
\lesssim \|f\|_{L^p(\mathbb R^d)}.	\]
The conclusion follows by density of $C_0^\infty(\mathbb R^d)$ in $L^p(\mathbb R^d)$.
\end{proof}

\begin{proof}[Proof of Proposition \ref{p:endpoint_strong}]
Suppose that
\[	\|\Pi_{n+\lambda}^d-\Pi_n^d\|_{p\to q}
\lesssim n^{d(\frac1p-\frac1q)-2}	\]
holds uniformly in $n$. By Lemma \ref{l:br_transfer}, the Bochner--Riesz operator $\mathcal{R}_{-2}^d$ is bounded from $L^p(\mathbb R^d)$ to $L^q(\mathbb R^d)$. However, the first two inequalities in the necessary condition \eqref{e:br_necessary2} imply that this is impossible whenever $(1/p,1/q)\in [A_2^d,B_2^d]\cup [A_2^{d\prime},B_2^{d\prime}]$.
\end{proof}

\subsection{The case of an odd spectral gap}\label{sec:odd}
We conclude this section by considering the case where $\lambda$ is a fixed positive odd integer. In this case, not only does the improvement in the $L^1\to L^\infty$ estimate fail, but no improvement over the estimates for a single projection is possible for any pair $(p,q)$. This follows from a simple observation based on the antipodal symmetry of spherical harmonics.

Let $U$ denote the antipodal reflection operator on $\mathbb S^d$, defined by $Uf(\zeta)=f(-\zeta)$. By homogeneity, we have $U\Pi_n^d=(-1)^n\Pi_n^d$. Thus, when $\lambda$ is odd,
\[	U(\Pi_{n+\lambda}^d-\Pi_n^d) =(-1)^{n+1}(\Pi_{n+\lambda}^d+\Pi_n^d).	\]
As $U$ is an isometry on every $L^q(\mathbb S^d)$, it follows that
\begin{equation}\label{e:odd_norm}
\|\Pi_{n+\lambda}^d-\Pi_n^d\|_{p\to q} = \|\Pi_{n+\lambda}^d+\Pi_n^d\|_{p\to q}
\end{equation}
for all $1\le p,q\le\infty$.

Writing each of the projections $\Pi_n^d$ and $\Pi_{n+\lambda}^d$ as a linear combination of their sum and difference, and using \eqref{e:odd_norm} and the triangle inequality, we obtain
\[	\max\big\{\|\Pi_n^d\|_{p\to q}, \|\Pi_{n+\lambda}^d\|_{p\to q} \big\}
 \le \|\Pi_{n+\lambda}^d-\Pi_n^d\|_{p\to q} 
 \le \|\Pi_n^d\|_{p\to q} +\|\Pi_{n+\lambda}^d\|_{p\to q}.	\]
Consequently, throughout the range of exponents in which the sharp estimates \eqref{e:spec} are available, we have
\[	\|\Pi_{n+\lambda}^d\pm\Pi_n^d\|_{p\to q} \simeq \|\Pi_n^d\|_{p\to q}.	\]
In particular, the assumption that $\lambda$ is even in Theorem \ref{t:diff} is essential for any improvement in the power of $n$ over the estimates for a single projection.

\bigskip

\providecommand{\bysame}{\leavevmode\hbox to3em{\hrulefill}\thinspace}
\providecommand{\MR}{\relax\ifhmode\unskip\space\fi MR }
\providecommand{\MRhref}[2]{%
  \href{http://www.ams.org/mathscinet-getitem?mr=#1}{#2}
}
\providecommand{\href}[2]{#2}

\makeatletter
\renewcommand{\@biblabel}[1]{#1.}
\makeatother

\end{document}